\documentclass[11pt,a4paper]{article}
\usepackage[T1]{fontenc}
\usepackage{lmodern}
\usepackage[hmargin=26mm,top=27mm,bottom=28mm]{geometry}
\usepackage{amsmath,amssymb,amsthm,mathrsfs}
\usepackage{graphicx,booktabs}
\usepackage[font=small,labelfont=bf,labelsep=period]{caption}
\usepackage{placeins,needspace}
\usepackage{microtype}
\usepackage{hyperref}
\hypersetup{
  hidelinks,
  pdftitle={Optimal Auxiliary Space Preconditioners for Morley Discretizations on Graded Tetrahedral Meshes},
  pdfauthor={Zijun Jia, Jingzhi Li, and Shuo Zhang},
  pdfkeywords={Morley element, auxiliary space preconditioning, graded tetrahedral meshes, multilevel decomposition, singular perturbation, biharmonic problem}
}

\numberwithin{equation}{section}
\newtheorem{theorem}{Theorem}[section]
\newtheorem{lemma}[theorem]{Lemma}
\newtheorem{proposition}[theorem]{Proposition}
\newtheorem{corollary}[theorem]{Corollary}
\theoremstyle{remark}
\newtheorem{remark}[theorem]{Remark}

\newcommand{\email}[1]{\href{mailto:#1}{\nolinkurl{#1}}}
\newcommand{\R}{\mathbb R}
\newcommand{\Z}{\mathbb Z}
\newcommand{\T}{\mathcal T}
\newcommand{\F}{\mathcal F}
\newcommand{\A}{\mathcal A}
\newcommand{\D}{\mathcal D}
\newcommand{\E}{\mathcal E}
\newcommand{\W}{\mathscr W}
\newcommand{\ep}{\varepsilon}
\newcommand{\Om}{\Omega}
\newcommand{\Ga}{\Gamma}
\newcommand{\norm}[1]{\lVert#1\rVert}
\DeclareMathOperator{\diag}{diag}
\DeclareMathOperator{\dist}{dist}

\title{Optimal Auxiliary Space Preconditioners for Morley Discretizations on Graded Tetrahedral Meshes}
\author{Zijun Jia\thanks{Department of Mathematics, Southern University of Science and Technology, Shenzhen 518055, People's Republic of China (\email{12631026@mail.sustech.edu.cn}, \email{li.jz@sustech.edu.cn}).}
\and Jingzhi Li\footnotemark[1]
\and Shuo Zhang\thanks{LSEC, ICMSEC, NCMIS, Academy of Mathematics and Systems Science, Chinese Academy of Sciences, Beijing 100190, People's Republic of China (\email{szhang@lsec.cc.ac.cn}).}}
\date{}

\begin{document}
\maketitle

\begin{abstract}
We construct an auxiliary space preconditioner for Morley discretizations of
$\Delta^2$ and $\varepsilon^2\Delta^2-\Delta$ on arbitrarily graded,
shape-regular tetrahedral meshes. Both clamped and simply supported boundary
conditions are treated on general Lipschitz polyhedra. The construction rests
on two stable decompositions, each controlling the bending and Dirichlet
energies simultaneously. The first reduces the Morley problem to an auxiliary
problem on continuous piecewise linear functions involving jumps of normal
derivatives. We show that the squared discrete Laplacian norm need not
control the clamped jump energy uniformly, even on a cube. The second
decomposition uses boundary-adapted cubic splines to precondition the
auxiliary problem directly. For a uniformly coercive interior penalty
formulation with bounded penalties, the condition number is bounded
independently of mesh size, grading, and $\varepsilon$, including the Poisson limit.
The preconditioner admits a deterministic linear-time implementation
without a refinement history.
\end{abstract}

\begin{quote}

\end{quote}

\section{Introduction}\label{sec:intro}
On a bounded Lipschitz polyhedron $\Om\subset\R^3$ we consider
two problems with load $f\in L^2(\Om)$,
\[
 \Delta^2 u=f,\qquad \ep^2\Delta^2u-\Delta u=f,\quad 0\le\ep\le1,
\]
with clamped or simply supported boundary conditions and the Dirichlet
condition at $\ep=0$. On a mesh graded towards a reentrant edge,
bending dominates at scales below $\ep$ and diffusion at larger scales.
Can one solve the Morley systems in linear work regardless of where
the transition occurs?

Zhang and Xu \cite{ZX} left open the extension of their planar auxiliary
space method to three dimensions and the removal of quasi-uniformity.
Feng and Zhang \cite{FZ} treated clamped planar Morley elements on
shape-regular grids. Plate solvers \cite{PB,Br96,Br99,TX} use nested
refinements or quasi-uniform coarse spaces. Bisection trees supply a
hierarchy on graded grids \cite{CNX}. For second order problems
Grasedyck, Wang, and Xu \cite{GWX} build one in $O(N\log N)$ work under
algebraic scale bounds. Here only the final shape-regular mesh of $N$
tetrahedra is given.

For singular perturbations, Huang, Shi, and Wang \cite{HSW} use planar
stream functions and a discrete Stokes complex. Cui and Huang \cite{CH}
decouple the three-dimensional problem on contractible domains into Poisson
and generalized Stokes systems. We precondition the primal Morley
system \cite{WX,MWX} directly, allowing cavities and handles. An all-face
interior penalty form \cite{WHTZ,DG} for the second order term permits
the same unknowns down to $\ep=0$.

We use the auxiliary space method \cite{SC,Xu,HX} twice. Write $A(w,w)$
for the Morley energy, with $(\ep,\alpha)=(1,0)$ for pure bending and
$\alpha=1$ for the perturbed problem. For a continuous piecewise linear
function $p$ of zero trace, $Pp$ retains edge means and averages normal slopes
across interior faces. On boundary faces it retains the slope for simple
support and sets it to zero for clamping. With element diameter $h_T$,
$h_F=|F|^{1/2}$, unit face normal $n_F$ and brackets denoting jumps, set
\[
 \D(w)=\sum_T(\ep^2h_T^{-4}+\alpha h_T^{-2})\norm w_T^2,\qquad
 J_k(p)=\sum_{F\in\F_k}h_F^{-1}\norm{[\partial_{n_F}p]}_F^2 .
\]
We use $L^2$ norms. For clamping $\F_1$ contains all faces, with one-sided
boundary traces. For simple support $\F_2$ contains only interior faces.
Our first decomposition gives
\begin{equation}\label{eq:firstintro}
 A(w,w)\asymp\min_p\{\D(w-Pp)+\E(p)\},\qquad
 \E(p)=\ep^2J_k(p)+\alpha |p|_{H^1}^2 .
\end{equation}
The first term calls for local relaxation. Can we invert $\E$ by Poisson
solves as on quasi-uniform planar meshes \cite{ZX}? A nodal Laplacian
sums signed jumps before squaring. On a graded star the sums can vanish
on successive rings while the jump energy grows geometrically inwards.
Our example lies in a cube, free of reentrant edges \cite{Grisvard}.

We therefore decompose $\E$ directly. Smooth $p$ on vertex stars and
expand the result in cubic splines at scales $H_\ell=2^{-\ell}H_0$
for a fixed coarse scale $H_0$. Let $T_hc$ interpolate the sum of the
locally selected splines at the mesh vertices, with coefficient vector
$c_\ell$ at level $\ell$. The second decomposition reads
\begin{equation}\label{eq:secondintro}
 \E(p)\asymp\min_c\left\{\D(p-T_hc)+
 \sum_\ell(\ep^2/H_\ell+\alpha H_\ell)\norm{c_\ell}_{\ell^2}^2\right\}.
\end{equation}
In each minimum we construct a single competitor that controls
both energies. Separate constructions would bound the sum of two
minima, which can be smaller than the minimum of the sum. In particular
we add the two costs of a level \emph{before} inversion.

For fixed domain and shape regularity, the condition number is uniform
in mesh size, grading and $\ep$. For $\alpha=1$ the bounded penalty
must exceed a trace bound by a fixed relative margin. Two-scale refinement
handles even splines meeting $O(N)$ vertices. With linear-cost relaxation,
setup, storage and the work for a fixed relative energy reduction by
preconditioned conjugate gradients are $O(N)$.

The remainder of this paper is structured as follows.
In Section~\ref{sec:model}, we introduce the Morley discretizations and
establish the Poisson limit. Section~\ref{sec:split} gives the first
decomposition and the counterexample on a cube. To obtain the second
decomposition in Section~\ref{sec:work}, we smooth continuous piecewise
linear functions on vertex stars (Section~\ref{sec:recon}) and expand
the result in boundary-adapted splines (Section~\ref{sec:spline}).
Section~\ref{sec:solver} assembles the preconditioners and proves the
work bounds. Four numerical experiments in Section~\ref{sec:num}
precede the conclusions in Section~\ref{sec:conclusions}.

\section{Morley discretizations on graded meshes}\label{sec:model}
\subsection{The variational problem and the mesh}
Let $\Om\subset\R^3$ be a fixed bounded connected Lipschitz polyhedron.
In a finite triangulation of $\Ga=\partial\Om$, let $\W$ be the union
of the closed edges separating noncoplanar triangles. The components
$F_1,\ldots,F_{N_F}$ of $\Ga\setminus\W$ are open in their planes.
A face may have several sectors at a vertex. We impose no planar
Lipschitz condition there. Set
\begin{equation}\label{eq:spaces}
 V_1=H^2_0(\Om),\qquad V_2=H^2(\Om)\cap H^1_0(\Om),\qquad
 \mathcal P=\{(1,0)\}\cup([0,1]\times\{1\}).
\end{equation}
For $(\ep,\alpha)\in\mathcal P$ take $V=V_k$ if $\ep>0$ and its
gradient-norm completion $H^1_0(\Om)$ otherwise. Seek $u\in V$ with
\begin{equation}\label{eq:weak}
 \ep^2(D^2u,D^2z)+\alpha(\nabla u,\nabla z)=(f,z)
 \qquad(z\in V).
\end{equation}
At $\ep=0$ omit the Hessian term. For $\ep>0$, $k=1$ gives clamping
and $k=2$ simple support (natural condition $\partial_{nn}u=0$ on
open faces for smooth $u$).

Let $\T$ be any conforming mesh of $N$ tetrahedra resolving the faces,
with diameters $h_T$ and inradii $\rho_T$ satisfying $h_T/\rho_T\le\gamma$.
Set $h_{\max}=\max_T h_T$. We use all ordered derivatives in
$|\cdot|_{m,D}$, omit $D=\Om$ and denote broken derivatives by a
subscript $h$. Constants in $\lesssim$ and $\asymp$ depend only on
$\Om,\gamma$ and the specified fixed parameters. Matrix inequalities
refer to quadratic forms.

\begin{lemma}\label{lem:scale}
Each vertex star is face connected and contains boundedly many
elements of comparable diameter.
The patches $\omega_T$ formed by their union over the vertices of $T$
have bounded overlap. With $h_z=\min_{T\ni z}h_T$, the continuous linear
interpolant $g$ of the $h_z$ satisfies
\begin{equation}\label{eq:g}
 g|_T\asymp h_T,\qquad |g(x)-g(y)|\lesssim |x-y|
 \quad(x,y\in\bar\Om).
\end{equation}
\end{lemma}
\begin{proof}
Compactness after normalization bounds solid angles and relative edge
lengths below. The spherical link of a star is connected and admits paths
avoiding triangulation vertices. The resulting bounded face chains give
comparable diameters, bounded overlap and $|\nabla g|\lesssim1$.
Nearby points in a Lipschitz graph box can be joined by lifting both
by the Lipschitz constant times their tangential separation, joining
and descending. A finite cover by smaller boxes and interior balls,
with fixed paths between them for distant pairs, gives paths of length
$O(|x-y|)$. Integrate along them to obtain \eqref{eq:g}.
\end{proof}

\begin{figure}[!tbp]
\centering
\includegraphics[width=\linewidth]{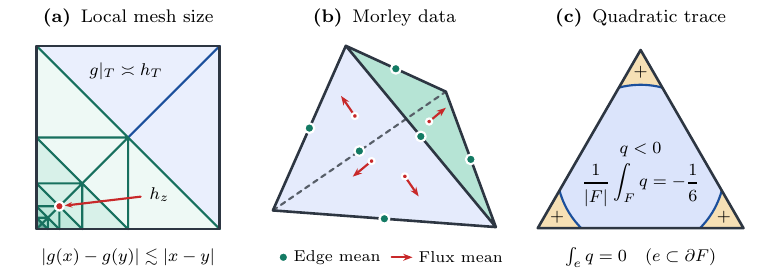}
\caption{A graded corner section (a), tetrahedral Morley data (b), and a quadratic face trace (c).}\label{fig:morley}
\end{figure}

\subsection{Degrees of freedom and discrete energies}
On every $T$ use $\mathbb P_2(T)$. The dots in Figure~\ref{fig:morley}(b)
denote the six edge means and the arrows the four means of
$\partial_{n_F}$ for fixed unit normals $n_F$. These data
determine the mean gradient on each face. Indeed, for a constant tangent
$\tau$, integration on the triangle gives
\begin{equation}\label{eq:flux}
 \int_F\partial_\tau w=\sum_{e\subset\partial F}
 (\tau\cdot\nu_{Fe})\int_e w,\qquad
 |T|D^2w=\sum_{F\subset\partial T}\int_F\nabla w\otimes n_{TF},
\end{equation}
where the conormals and element normals are outward. Zero data thus
give an affine polynomial vanishing at all edge midpoints, proving
unisolvence. In $M_{h,k}$ the data are single valued. Boundary edge
means vanish, as do boundary fluxes for $k=1$.

Write $w|_T=\sum_{\beta\subset T}w_\beta\phi_\beta$ in the basis dual
to these data. Set $r_\beta=0$ for an edge and $r_\beta=1$ for a flux.
Unisolvence on the normalized compact family and dilation give
\begin{equation}\label{eq:scales}
 \norm{w}_T^2\asymp\sum_{\beta\subset T} h_T^{3+2r_\beta}w_\beta^2,
 \qquad
 |\phi_\beta|_{m,T}^2\asymp h_T^{3+2r_\beta-2m},\quad m=0,1,2 .
\end{equation}
No basis function is affine, as opposite edge means of an affine
function have the same pair sum and zero edge means imply zero.

Orient $n_F$ out of the plus element, write $[w]=w^+-w^-$, and use
arithmetic averages in braces. Boundary traces are one sided. For both
values of $k$ we use the following form in mean coordinates
\cite[eq.~(3.1)]{WHTZ}, with scalar penalty $\sigma_0$,
\begin{align}
 A(w,z)&=\ep^2(D_h^2w,D_h^2z)+\alpha b_h(w,z),\label{eq:A}\\
 b_h(w,z)&=(\nabla_hw,\nabla_hz)+
 \sum_{F\in\F_1}\big\{\sigma_0 h_F^{-1}([w],[z])_F
 \nonumber\\[-2pt]
 &\hspace{28mm}-(\{\partial_{n_F}w\},[z])_F
 -([w],\{\partial_{n_F}z\})_F\big\}.\label{eq:b}
\end{align}

\begin{lemma}\label{lem:penalty}
Set
\begin{equation}\label{eq:trace}
 C_t=\tfrac83\max_{T\in\T} |T|^{-1}\sum_{F\subset\partial T}|F|^{3/2}\lesssim 1,
\end{equation}
and assume $(1+\eta)C_t\le\sigma_0\le\overline{\sigma}$ with
$\eta>0$ and $\overline{\sigma}<\infty$ independent of the mesh and
$\ep$. This is the standing penalty condition whenever $\alpha=1$. Then
\begin{equation}\label{eq:coercive}
 \sum_{F\in\F_1}h_F^{-1}\norm{[w]}_F^2\lesssim |w|_{1,h}^2,\qquad
 b_h(w,w)\asymp |w|_{1,h}^2,\quad w\in M_{h,k},
\end{equation}
where the jump bound depends only on $\gamma$. The lower and upper
constants for $b_h$ depend only on $\eta$ and on
$\gamma,\overline{\sigma}$, respectively. Both constituent matrices in
\eqref{eq:A} are positive definite.
\end{lemma}
\begin{proof}
Subtract the same edge mean on both sides of $F$, or zero at the
boundary. On normalized elements the gradient norm controls the trace
of a quadratic with zero edge mean by finite dimensionality. Scaling and summing give the first inequality.
For affine $q$ let $s,Q$ be the sum and sum of squares of its three
face values at the vertices, and $b$ the opposite value. The face
and volume means of $q^2$ are $(Q+s^2)/12$ and
$(Q+b^2+(s+b)^2)/20$. Since $b^2+(s+b)^2\ge s^2/2$ and $s^2\le3Q$,
their ratio is at most $8/3$. Apply this to each normal slope and
use convexity of the square in averaging to get
$\sum_{F\in\F_1} h_F\norm{\{\partial_{n_F}w\}}_F^2\le C_t|w|_{1,h}^2$.
Cauchy--Schwarz and $2ab\le a^2+b^2$ give the positive lower factor
$1-\sqrt{C_t/\sigma_0}\ge 1-(1+\eta)^{-1/2}$ against the sum of the two positive terms.
The corresponding upper factor is $1+\sqrt{C_t/\sigma_0}\le2$.
The jump bound thus gives
$b_h(w,w)\le 2(1+C(\gamma)\overline{\sigma})|w|_{1,h}^2$.
Broken constants agree and vanish at the boundary.
For piecewise affines, \eqref{eq:flux} gives matching gradients, and
edge means give continuity. A global affine with zero boundary trace
vanishes.
\end{proof}

\begin{remark}\label{rem:consistency}
In barycentric coordinates on $F$, $q=\sum_{i=1}^3\lambda_i^2-2/3$
has zero mean on each edge but face mean $-1/6$
(Figure~\ref{fig:morley}(c)). For
smooth Dirichlet $u$ the first flux term in \eqref{eq:b} cancels the
face integrals, giving $b_h(u,w)=(-\Delta u,w)$ even for these tests.
\end{remark}

\subsection{Vertex averaging and the Poisson limit}
Let $V_{h0}$ be the space of continuous piecewise linear functions of
zero trace. For $w\in M_{h,k}$ define $I_Mw\in V_{h0}$ at each interior
vertex $z$ by averaging $w|_T(z)$ over all $T\ni z$.

\begin{lemma}\label{lem:vertex}
For $p=I_Mw$, any $T\in\T$ and both $m=1,2$,
\begin{equation}\label{eq:localIM}
 \sum_{i=0}^m h_T^{2i-2m}|w-p|_{i,T}^2
 \lesssim |w|_{m,\omega_T,h}^2 .
\end{equation}
\end{lemma}
\begin{proof}
Let $L_Tw$ interpolate $w|_T$ at the vertices. On each edge the
mean of $w-L_Tw$ has square bounded by $C h_T^{2m-3}|w|_{m,T}^2$ for
$m=1,2$ by scaling and affine exactness. The three edge means of $w$
agree across every face, so these remainders bound the midpoint jumps
of $L_Tw$, and hence its affine jump on the face, with exterior value
zero on boundary faces. Follow the chains of Lemma~\ref{lem:scale}
to each incident element, or to a boundary face at a boundary vertex.
Thus $|(L_Tw-p)(z)|^2\lesssim h_T^{2m-3}|w|_{m,\omega_T,h}^2$ at
each vertex of $T$. Affine scaling contributes $h_T^{3-2m}$ in
\eqref{eq:localIM}. For $w-L_Tw$ use polynomial scaling directly.
\end{proof}

\begin{lemma}\label{prop:limit}
Let $\alpha=1$, fix $f\in L^2(\Om)$, and let $u_h\in M_{h,k}$
solve $A(u_h,w)=(f,w)$ for all $w\in M_{h,k}$. For the Dirichlet Poisson
solution $u_0$ and the standing penalty bounds, as $h_{\max}+\ep\to0$,
\begin{equation}\label{eq:limit}
 |u_h-u_0|_{1,h}+\ep |u_h|_{2,h}\longrightarrow0 .
\end{equation}
\end{lemma}
\begin{proof}
Take $q\in C^\infty_c(\Om)$ and let $q_M$ match its Morley data.
Write $C_q$ for constants depending only on $q,\Om,\gamma$.
Subtracting the quadratic Taylor polynomial of $q$ on $T$, the remaining
edge and flux data are bounded by $C_qh_T^3$ and $C_qh_T^2$,
respectively. By \eqref{eq:scales} and polynomial inverse estimates,
$\norm{D^i(q-q_M)}_{L^\infty(T)}\le C_qh_T^{3-i}$ for $0\le i\le2$.
For $e=q-q_M$, scaling on each face gives
$h_F^{-1}\norm{[e]}_F^2+h_F\norm{\{\partial_{n_F}e\}}_F^2
\le C_q^2h_F^7$. Summing, adding $|e|_{1,h}^2$, and using
$\sum_T |T|h_T^4\le|\Om|h_{\max}^4$ gives a bound $C_q^2h_{\max}^4$.
Cauchy--Schwarz and Lemma~\ref{lem:penalty} now yield
$|b_h(e,w)|\le C_q(1+\overline{\sigma})h_{\max}^2|w|_{1,h}$.
Also $|q_M|_{2,h}\le C_q$. By \eqref{eq:localIM},
\[
 |(f+\Delta q,w)|\lesssim
 \big(|u_0-q|_1+h_{\max}\norm{f+\Delta q}\big)|w|_{1,h}
\]
on adding and subtracting $I_Mw$ and testing the Poisson equation
with $I_Mw$. By Remark~\ref{rem:consistency},
\[
 A(u_h-q_M,w)=(f+\Delta q,w)+b_h(q-q_M,w)
              -\ep^2(D_h^2q_M,D_h^2w).
\]
Take $w=u_h-q_M$. The last term is bounded by $C_q\ep A(w,w)^{1/2}$.
Coercivity and the triangle inequality thus bound the limit
superior in \eqref{eq:limit} by $C|u_0-q|_1$. Density proves the result
without a uniform smoothness assumption on a boundary layer.
\end{proof}

\section{The first decomposition and the jump energy}\label{sec:split}
For symmetric positive definite $W$ and surjective $L$ the auxiliary
space lemma \cite{Xu,HX} reads
\begin{equation}\label{eq:inf}
 y^T(LWL^T)^{-1}y=\min_{Lx=y}x^TW^{-1}x .
\end{equation}
Indeed $WL^T(LWL^T)^{-1}y$ is feasible and $W^{-1}$-orthogonal to
$\ker L$. Write $\norm x_W^2=x^TWx$.

\subsection{Reduction to continuous piecewise linear functions}
Use $\D$ of the introduction for any piecewise $L^2$ function
and $J_k,\E$ as in \eqref{eq:firstintro}. Write
$d_T=\ep^2 h_T^{-4}+\alpha h_T^{-2}$, $j_F(p)=[\partial_{n_F}p]$ and
let $G$ represent $\E$ in the interior nodal basis of $V_{h0}$.
Only $J_1$ charges boundary slopes, whereas \eqref{eq:b} uses all faces
for both supports. Even $J_2$ is a squared norm, since matching normal
slopes imply a global affine function.

\begin{lemma}\label{lem:diag}
In mean coordinates, with $D=\diag A$, one has
\begin{equation}\label{eq:diagonal}
 A(w,w)\lesssim \D(w)\asymp w^TDw\asymp w^TR^{-1}w .
\end{equation}
Here $R$ is diagonal inversion or any fixed positive number of
zero-start symmetric Gauss--Seidel sweeps.
\end{lemma}
\begin{proof}
Apply Lemma~\ref{lem:penalty} to each global basis function.
By Lemma~\ref{lem:scale}, elements sharing a degree of freedom have
comparable diameter, so \eqref{eq:scales} yields $w^TDw\asymp\D(w)$.
Elementwise inverse estimates give $A(w,w)\lesssim\D(w)$.

Write $D^{-1/2}AD^{-1/2}=I+L+L^T$ with $L$ strictly lower triangular.
Each entry is bounded by one, and row and column counts are bounded by
Lemma~\ref{lem:scale}, including couplings across one face.
Consequently $\norm{I+L}\lesssim1$, while the symmetric part is at
least $I/2$. The inverse of one sweep in these coordinates is
$(I+L)(I+L)^T=I+L+L^T+LL^T$. Thus $R_1\asymp D^{-1}$ and
$0<R_1^{1/2}AR_1^{1/2}\le I$. In these variables the $m$-sweep
inverse action has multiplier $\sum_{i=0}^{m-1}(1-\lambda)^i\in[1,m]$.
\end{proof}

Pair $I_M$ with $P:V_{h0}\to M_{h,k}$ as in the introduction
\cite[Lemmas~3.6 and~3.7, Theorem~3.3]{ZX}. Its edge means are endpoint
averages. Its flux is $\{\partial_{n_F}p\}$ except on clamped faces,
where it is zero. On $\F_k$, $[\nabla p]=j_F(p)n_F$ by continuity
and the zero boundary trace.

\begin{lemma}\label{lem:transfer}
Enlarge $\omega_T$ by the vertex stars of all face neighbors of $T$.
Then
\begin{equation}\label{eq:contP}
 |Pp|_{2,h}^2\lesssim J_k(p),\qquad
 |Pp|_{1,h}^2\lesssim |p|_1^2,
\end{equation}
and, with $J_{k,T}$ the terms of $J_k$ on $\partial T$,
\begin{align}
 h_T^{-4}\norm{w-PI_Mw}_T^2+J_{k,T}(I_Mw)
 &\lesssim |w|_{2,\omega_T,h}^2,\label{eq:approx2}\\
 h_T^{-2}\norm{w-PI_Mw}_T^2+|I_Mw|_{1,T}^2
 &\lesssim |w|_{1,\omega_T,h}^2 .\label{eq:approx1}
\end{align}
\end{lemma}
\begin{proof}
On $T$ only fluxes differ between $Pp$ and $p$. The differences are
bounded by $|j_F(p)|$ on participating faces and vanish elsewhere.
Thus by \eqref{eq:scales}, for $m=0,1,2$,
\begin{equation}\label{eq:pdiff}
 |Pp-p|_{m,T}^2\lesssim
 h_T^{3-2m}\sum_{F\in\F_k,\ F\subset\partial T}\norm{j_F(p)}_F^2,
 \qquad \sum_{F\in\F_k}h_F\norm{j_F(p)}_F^2\lesssim |p|_1^2 .
\end{equation}
The second bound follows by scaling constant gradients. Together the
bounds imply \eqref{eq:contP} since $D_h^2p=0$.

For any $p\in V_{h0}$, $w\in M_{h,k}$ and $F\in\F_k$, the flux of
$w$ has zero mean jump. Thus $j_F(p)$ is the mean of $[\partial_{n_F}(p-w)]$.
Jensen's inequality and the polynomial trace estimate give
\[
 h_F^{-1}\norm{j_F(p)}_F^2\lesssim
 \sum_{K:\,F\subset\partial K}h_K^{-2}|p-w|_{1,K}^2 .
\]
For $p=I_Mw$ apply \eqref{eq:localIM} with $m=2$ on these elements and
\eqref{eq:pdiff} with $m=0$ to obtain \eqref{eq:approx2}.
For \eqref{eq:approx1} use $m=1$ in \eqref{eq:localIM} and
$h_F\norm{j_F(p)}_F^2\lesssim\sum_{K:\,F\subset\partial K}|p|_{1,K}^2$.
\end{proof}

We also have $P^TAP\asymp G$ under the penalty assumption.
The upper bound follows from \eqref{eq:contP} and \eqref{eq:coercive}.
For the converse take $w=Pp$. All six edge means of $w-p$ vanish on
$T$, excluding nonzero affines. Scaling and an inverse estimate give
$|w-p|_{1,T}\lesssim h_T|w|_{2,T}\lesssim|w|_{1,T}$.
The preceding face estimate gives $J_k(p)\lesssim|w|_{2,h}^2$,
and $|p|_1\lesssim |w|_{1,h}$. Now use \eqref{eq:coercive}.

\begin{theorem}\label{thm:split}
Under the standing penalty assumption for $\alpha=1$, uniformly
in $(\ep,\alpha)\in\mathcal P$ and $k=1,2$,
\begin{equation}\label{eq:split}
 A(w,w)\asymp\min_{p\in V_{h0}}\{\D(w-Pp)+\E(p)\}.
\end{equation}
The constants depend only on $\Om,\gamma$ and, when $\alpha=1$, on
$\eta,\overline{\sigma}$.
\end{theorem}
\begin{proof}
For arbitrary $p$, split $w=(w-Pp)+Pp$. Lemma~\ref{lem:diag}
bounds the first energy by $C\D(w-Pp)$, and \eqref{eq:contP} with
Lemma~\ref{lem:penalty} bounds the second by $C\E(p)$.
Conversely, for the single choice $p=I_Mw$, multiply \eqref{eq:approx2}
and \eqref{eq:approx1} by $\ep^2$ and $\alpha$, respectively. Bounded
overlap of the enlarged patches gives
$\D(w-Pp)+\E(p)\lesssim\ep^2|w|_{2,h}^2+\alpha|w|_{1,h}^2\lesssim A(w,w)$.
\end{proof}

\begin{corollary}\label{cor:assembly}
Under the hypotheses of Theorem~\ref{thm:split}, let $\mathcal B$ be
symmetric positive definite with $\mathcal B\asymp G^{-1}$. For $R$ as
in Lemma~\ref{lem:diag} and any symmetric linear correction $S$ with
$D^{-1}\lesssim S\lesssim A^{-1}$, both choices
\[
 B=R+P\mathcal B P^T,\qquad B=S+(I-SA)P\mathcal B P^T(I-AS)
\]
give a symmetric positive definite $B\asymp A^{-1}$.
\end{corollary}
\begin{proof}
Use \eqref{eq:inf} with $L=(I,P)$ and $W=\diag(R,\mathcal B)$. Then
\[
 \norm w_{(R+P\mathcal B P^T)^{-1}}^2
 =\min_p\{\norm{w-Pp}_{R^{-1}}^2+\norm p_{\mathcal B^{-1}}^2\}
 \asymp\norm w_A^2
\]
by \eqref{eq:diagonal} and \eqref{eq:split}. Next replace $(P,R)$ by
$((I-SA)P,S)$ and put $y=w-(I-SA)Pp$. Since $A^{1/2}SA^{1/2}\lesssim I$,
$I-SA$ is energy bounded, so
$\norm w_A^2\lesssim\norm y_{S^{-1}}^2+\E(p)$ by \eqref{eq:contP}.
Conversely, for $p=I_Mw$ the bounds on $S$ and \eqref{eq:diagonal} give
\[
 \norm y_{S^{-1}}^2\lesssim\D(w-Pp)+(Pp)^TASA(Pp)
 \lesssim\D(w-Pp)+\E(p)\lesssim \norm w_A^2
\]
by the proof of Theorem~\ref{thm:split}.
\end{proof}

\subsection{Failure of the discrete Laplacian comparison on a graded cube}
Let $K,M$ be the stiffness and mass matrices for continuous piecewise
linear functions with all vertices retained. For $p\in V_{h0}$ padded by
boundary zeros set $Q_1(p)=(Kp)^TM^{-1}Kp$. On quasi-uniform planar meshes,
Zhang and Xu \cite[Lemma~3.1]{ZX} compare $J_1$ with $Q_1$ to reduce the
clamped auxiliary problem to discrete Laplacians.

\begin{figure}[!htbp]
\centering
\includegraphics[width=\linewidth]{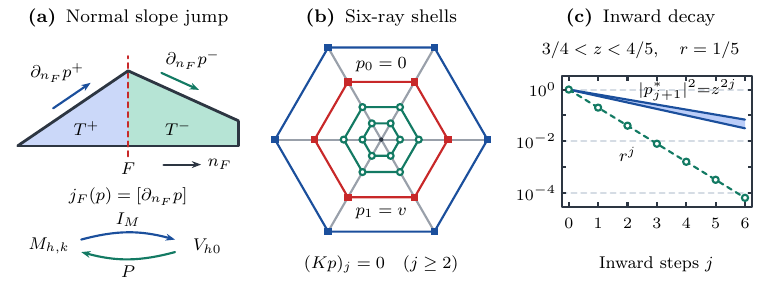}
\caption{Normal jumps and transfer (a), residual support on the shells (b), and inward decay (c).}\label{fig:jumps}
\end{figure}

Figure~\ref{fig:jumps}(a) contrasts averaging with differencing.
For any continuous piecewise linear function $q$, integration by parts gives
$q^TKp=\sum_F(j_F(p),q)_F$. Since $\sum_Fh_F\norm q_F^2\lesssim q^TMq$,
duality yields $Q_1\lesssim J_1$. The reverse can fail through cancellation.
 
\begin{proposition}\label{prop:cube}
There are conforming shape-regular meshes of a fixed cube with
$h_{\max}\to0$ and $\sup_{p\ne0} J_1(p)/Q_1(p)\to\infty$, even with
only $O(|\log h_{\max}|)$ geometric layers.
\end{proposition}
\begin{proof}
The columns of $X$, numbered 0 to 5, define rays from the origin.
Take the oriented triangles $\mathcal L$ given by
\begin{equation}\label{eq:rays}
 X=\begin{pmatrix}
 -12&20&1&-12&16&3\\-4&-4&1&5&4&1\\-12&-11&3&-4&-4&-1
 \end{pmatrix},\quad
 \begin{aligned}\mathcal L={}&(243,302,534,142,\\[-2pt]
                    &\phantom{(}201,154,031,351).\end{aligned}
\end{equation}
Each edge occurs once in each direction and each vertex link is a cycle.
The positive determinants $500,152,4,396,8,60,2324,373$ put adjacent
radial images on opposite sides of their common edge. Thus regular
directions have constant multiplicity, equal to one since replacing
each column in turn by $(1,2,5)^T$ gives no zeros and three positive
determinants only for $302$ ($8,2,272$). Each link winds positively,
hence once, so the triangles bound a star about the origin.

For $a<b<c$ join each triangle to its copy scaled by $r=1/5$ (primed)
using $(a,b,c,c')$, $(a,b,b',c')$, $(a,a',b',c')$. Indeed, for ray
coordinates $\xi_i\ge0$, $r\le\sum\xi_i\le1$, assign the first
$(\sum\xi_i-r)/(1-r)$ units in index order to outer vertices and
divide the rest by $r$ for inner weights. The three break positions
give these tetrahedra with matching diagonals. Repeat for $L$ shells
and cone the last ring to the origin.

Write the stiffness of the outermost shell as
$\left(\begin{smallmatrix}K_{00}&K_{01}\\ K_{01}^T&K_{11}\end{smallmatrix}\right)$
in outer and inner order. Its equilibrium pencil is
\begin{equation}\label{eq:pencil}
 \mathscr{P}(z)=K_{01}^T+z(K_{11}+rK_{00})+rz^2 K_{01},\qquad
 \det\mathscr{P}(3/4)>0>\det\mathscr{P}(4/5).
\end{equation}
For edges $a,b,c$ from the first vertex, let the last three rows of $U$
be $b\times c,c\times a,a\times b$ and the first their negative sum. Assembling
$UU^T/(6|a\cdot(b\times c)|)$ over the 24 tetrahedra in rational
arithmetic gives determinants in $(5,6)\cdot10^{18}$ and $-(7,8)\cdot10^{17}$,
respectively. Thus $\mathscr P(z)v=0$ for some $3/4<z<4/5$, $|v|=1$.

Fix the ring values $p_0=0$, $p_1=v$ and minimize the Dirichlet
integral inward, including the cap. Take $p_j^*=z^{j-1}v$ on rings
$1\le j\le L$ and zero elsewhere. The shell between rings
$j$ and $j+1$ has stiffness scaled by $r^j$. Thus for $2\le j<L$,
\[
 r^{1-j}(Kp^*)_j=K_{01}^Tp_{j-1}^*+(K_{11}+rK_{00})p_j^*
                   +rK_{01}p_{j+1}^*=z^{j-2}\mathscr P(z)v=0 .
\]
Let $E$ be the energy of $d=p-p^*$ on shells $1,\ldots,L-1$.
Radial differences annihilate the constant kernel of each shell.
Scale, telescope from $d_1=0$ and apply Cauchy--Schwarz to obtain
\begin{equation}\label{eq:diff}
 \sum_{j=1}^{L-1}r^j|d_{j+1}-d_j|^2\lesssim E,\qquad
 |d_i|\lesssim r^{-i/2}E^{1/2}.
\end{equation}
In the energy comparison drop the minimizer's cap energy. Only the last ring force
$r^{L-1}(K_{01}^Tp^*_{L-1}+K_{11}p_L^*)$ enters the cross term, so
$E\lesssim r^{L-1}z^{L-2}|d_L|+r^Lz^{2L-2}$, the last term from
the cap of $p^*$. Substituting \eqref{eq:diff} and absorbing $E/2$
gives $E\lesssim r^Lz^{2L-2}$, hence
$|d_i|/z^{i-1}\lesssim(\sqrt r\,z)^{L-i}$.
By stationarity $Kp$ is supported on rings 0 and 1
(Figure~\ref{fig:jumps}(b)). Fixed stencils, bounded $p_2$ and lumped
masses bounded below there give $Q_1\lesssim1$ by mass equivalence.

On two shells the data $(v,zv,z^2v)$ have positive interior jump
energy. Otherwise a single affine function would fit all three rings,
forcing $(z-1)(z-r)=0$ on a ray with nonzero data. Starting at ring
$L-j_0$, the relative errors on three rings are $O((\sqrt r\,z)^{j_0-2})$.
Since $z^2/r>45/16$ (Figure~\ref{fig:jumps}(c)), continuity and scaling
give, for sufficiently large fixed $j_0$ and $L>j_0$,
\begin{equation}\label{eq:lowerstar}
 J_1(p)\gtrsim r^{-(L-j_0)}z^{2(L-j_0-1)}
 \gtrsim (z^2/r)^L .
\end{equation}

Enclose the star strictly in a cube. Each ray cone cuts out a convex
cell beyond its outer triangle. Triangulate these matching cells by
recursively coning the least vertex to opposite facets in a common
ordering. Cone the star to the origin, ordered first. Map each ordered
tetrahedron to $[0,e_1,e_1+e_2,(1,1,1)]$ and subdivide on the grid
$\tau=2^{-L}$ by ordering fractional parts in each small cube.
Restriction to a face deletes one vertex, giving a conforming mesh
with finitely many similarity types. The only child containing $0$ is
$0\le x_3\le x_2\le x_1\le\tau$, so the new star at the origin is the
original star scaled by $\tau$. Replace it by the $L$ shells and cap.
Extend $p$ by zero. Since $Kp$ scales by $\tau$ and the relevant
masses are $\gtrsim\tau^3$, we obtain
$Q_1\lesssim\tau^{-1}$ and $J_1\gtrsim\tau^{-1}(z^2/r)^L$ by
\eqref{eq:lowerstar}, with $h_{\max}\asymp\tau$.
\end{proof}

\section{Smooth reconstruction of the auxiliary space}\label{sec:recon}
\subsection{Reconstruction on vertex stars}
To invert $G$ directly we recover curvature by spreading jumps over
vertex stars while preserving affines locally \cite{SZ}.

\begin{lemma}\label{lem:recon}
For $p\in V_{h0}$ there is a linear choice $v\in C^\infty(\bar\Om)\cap V_k$
such that
\begin{align}
 \sum_T\left(h_T^{-4}\norm{p-v}_T^2+
 h_T^{-2}|p-v|_{1,T}^2+|v|_{2,T}^2\right)&\lesssim J_k(p),\label{eq:R2}\\
 \sum_T h_T^{-2}\norm{p-v}_T^2+|p-v|_1^2
 &\lesssim\sum_{F\in\F_k}h_F\norm{j_F(p)}_F^2
 \lesssim |p|_1^2.\label{eq:R1}
\end{align}
The function vanishes near $\Ga$ for $k=1$ and near $\W$ for $k=2$.
\end{lemma}

\begin{figure}[!htbp]
\centering
\includegraphics[width=\linewidth]{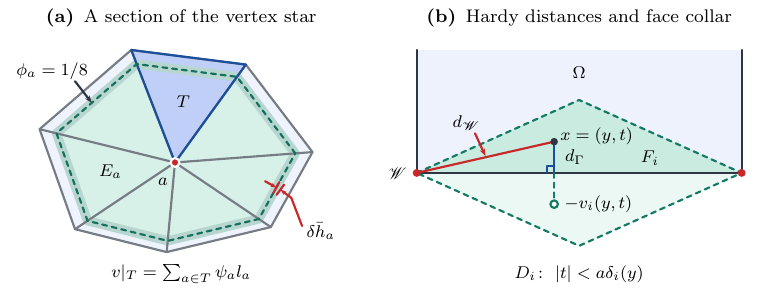}
\caption{Smoothing on a vertex star (a) and the two Hardy distances in a face collar (b).}\label{fig:recon}
\end{figure}

\begin{proof}
Use all nodal hats $\phi_a$, with $\bar h_a=\max_{T\ni a}h_T$.
For a nonnegative smooth unit mollifier
$\varphi$ supported in the unit ball and positive on the half ball, put
\begin{equation}\label{eq:moll}
 E_a=\{x\in\Om:\phi_a(x)>1/8\},\qquad
 \theta_a=\varphi_{\delta \bar h_a}*{\bf1}_{E_a},\qquad
 \psi_a=\theta_a/\sum_b\theta_b ,
\end{equation}
where $\varphi_r(x)=r^{-3}\varphi(x/r)$. The paths of Lemma~\ref{lem:scale}
give $\phi_a$ Lipschitz constant $C/\bar h_a$ even across exterior gaps.
For small fixed $\delta$, $\operatorname{supp}\theta_a\cap\bar\Om\subset\{\phi_a>1/16\}$
(Figure~\ref{fig:recon}(a)). At each $x\in\bar\Om$ some $\phi_a(x)\ge1/4$,
so $B(x,\delta\bar h_a)\cap\Om\subset E_a$. The cone condition on the
half ball bounds the denominator below. Only the four vertices of $T$
contribute there, $\sum_a\psi_a=1$ and $\bar h_a\asymp h_T$ gives
$\norm{D^i\psi_a}_{L^\infty(T)}\lesssim h_T^{-i}$ for $i\le2$.

Write $l_T$ for the affine extension of $p|_T$. Choose $l_a=l_T$ from
a fixed incident element for interior $a$. Set $l_a=0$ on $\Ga$ for
$k=1$ and on $\W$ for $k=2$. For $k=2$, $a\in F_i$, choose $l_a$ from
an incident element with a face on $F_i$. Then $l_a=c_a n_i\cdot(x-a)$
with $n_i$ the inward normal. Hence $v=\sum_a\psi_a l_a$ has zero
trace, can retain a normal slope on $F_i$ and vanishes in the claimed
neighborhoods by support separation.

Let $\mu_T^2$ be the sum of $|j_F(p)|^2$ over participating faces incident
to vertices of $T$. Along a star chain the gradient changes by just
the normal jump. At a clamped vertex the last gradient at a boundary
triangle is controlled by the boundary jump. At a wireframe vertex
two chains reach faces with nonparallel normals. Each final gradient lies on the corresponding normal line.
The sum of distances to these two lines controls the length of any
vector, by compactness on the unit sphere. Thus
$|\nabla(l_a-l_T)|\lesssim \mu_T$ in all cases. As $l_a(a)=l_T(a)$,
differentiating $\sum_{a\in T}\psi_a(l_a-l_T)$ gives
\begin{equation}\label{eq:both}
 |v-p|_{m,T}^2\lesssim h_T^{5-2m} \mu_T^2,\qquad m=0,1,2 .
\end{equation}
The two sums reduce respectively to $\sum_T h_T \mu_T^2$ and
$\sum_T h_T^3 \mu_T^2$. Bounded overlap and \eqref{eq:pdiff} finish
the proof.
\end{proof}

\subsection{The two boundary conditions and Hardy's inequality}
For a closed set $S$ write $d_S(x)=\dist(x,S)$. Near an interior
point of $F_i$ take $u$ equal to the inward distance $t$, localized
by a smooth cutoff. Then $u\in V_2$, yet $u/d_\Ga^2=1/t$ locally
fails to be square integrable. There $d_\W$ stays bounded away
from zero (Figure~\ref{fig:recon}(b)).

\begin{lemma}\label{lem:Hardy}
For $u\in H^1_0(\Om)$ one has
$\norm{u/d_\Ga}\lesssim |u|_1$. For $u\in V_k$ and
$S_1=\Ga$, $S_2=\W$ one has
\begin{equation}\label{eq:hardy}
 \norm{u}_{H^2(\Om)}+\norm{u/d_{S_k}^2}+
 \norm{\nabla u/d_{S_k}}\lesssim |u|_2 .
\end{equation}
\end{lemma}
\begin{proof}
The full norm estimate follows from
$|u|_1^2=-(u,\Delta u)\le\sqrt3\norm u |u|_2$ and Poincar\'e's
inequality, without assuming convexity.

In a smaller graph box the vertical height $t$ satisfies $t\asymp d_\Ga$.
For $w$ vanishing near zero, integration of $(t^{1-2m})'|w|^2$
and Cauchy--Schwarz give
\begin{equation}\label{eq:line}
 \int_0^b t^{-2m}|w|^2\,dt
 \le \frac4{(2m-1)^2}\int_0^b t^{2-2m}|w'|^2\,dt,\quad m=1,2,
\end{equation}
since the term at $b$ has favorable sign. Use $m=1$ for $u$ and, for
clamping, also for each derivative, then $m=2$ for $u$. Integrate over
the bases of a finite graph cover and use unweighted bounds elsewhere.
Conclude by density and Fatou's lemma.

For simple support take cylindrical coordinates $(r,\theta,z)$ about
an edge of opening $\omega$. On almost every angular arc the endpoints
of $g(\theta)=\nabla u$ lie on the respective normal lines by tangential
differentiation of the zero trace and one-dimensional traces on annuli
away from the axis. Nonparallel normals give
$|g(0)|+|g(\omega)|\lesssim |g(0)-g(\omega)|\lesssim
\norm{\partial_\theta g}_{L^2(0,\omega)}$. Apply the fundamental
theorem of calculus and $|\partial_\theta g|\le r|D^2u|$ to obtain
\begin{equation}\label{eq:sector}
 \int \big(r^{-4}|u|^2+r^{-2}|\nabla u|^2\big)\,d\theta
 \lesssim\int |D^2u|^2\,d\theta ,
\end{equation}
where the first term uses $u=0$ at an endpoint and
$|\partial_\theta u|\le r|g|$. The arc may have length greater than
$\pi$.

At a geometric vertex the domain agrees locally with a polyhedral
cone. On its spherical link take disjoint small caps about the edge
directions. Each cap cuts out a full dihedral sector at fixed $r,z$,
with $d_\W\asymp r$. The radial distance to the vertex is constant
on each arc. Integrate \eqref{eq:sector} there with measure $r\,dr\,dz$.
Outside the caps $d_\W$ is comparable to that radial distance.
On the full connected conical annulus $1/2<|x|<1$ subtract an affine
polynomial matching the mean and mean gradient. Two Poincar\'e
inequalities bound the $H^2$ remainder by the Hessian. Its traces on
two nonparallel faces determine and bound the polynomial since $u$
has zero trace. Thus $R^{-4}\norm u^2+R^{-2}\norm{\nabla u}^2
\lesssim\norm{D^2u}^2$ on each dilated annulus $R/2<|x|<R$.
Sum over dyadic annuli for the region off the caps. Cover the remaining
edges by finitely many cylinders and use unweighted bounds elsewhere.
\end{proof}

\section{Simultaneous multilevel decompositions}\label{sec:spline}
A unit-height spline of diameter $H$ in three dimensions has squared
seminorms of orders $H$ and $H^{-1}$ in $H^1$ and $H^2$. We seek one
expansion realizing both multilevel bounds \cite{BPX,DK,Oswald}.

\subsection{Cardinal cubic splines}
Write $B_3$ for the convolution of four indicators of $[-1/2,1/2]$,
$\Phi(x)=\prod_{d=1}^3 B_3(x_d)$ and $\Phi_{H,j}(x)=\Phi(x/H-j)$.
All chart coordinates are orthonormal. Set $H_\ell=2^{-\ell}H_0$
for $\ell\ge0$, with fixed $H_0$ large enough that the coordinates
of $\bar\Om$ in each chart lie strictly between $-3H_0$ and $3H_0$.
The synthesis operator is $R_H c=\sum_{j\in\Z^3}c_j\Phi_{H,j}$.

\begin{figure}[!htbp]
\centering
\includegraphics[width=\linewidth]{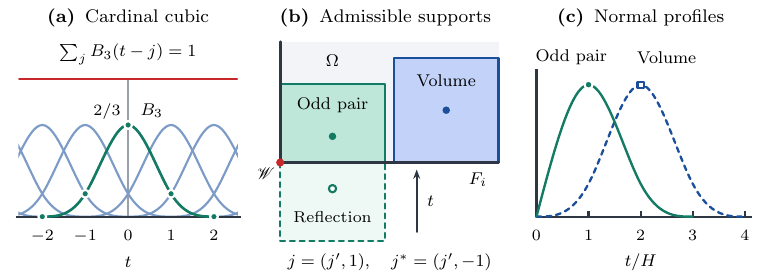}
\caption{Cardinal cubic translates (a), admissible supports (b), and normal profiles (c).}\label{fig:splines}
\end{figure}

\begin{lemma}\label{lem:cubic}
The spaces generated by the translates are nested under halving,
and
\begin{equation}\label{eq:riesz}
 (17/315)^3 H^3\norm c_{\ell^2}^2\le\norm{R_H c}_{\R^3}^2
 \le H^3\norm c_{\ell^2}^2,\quad
 |R_H c|_{m,\R^3}\lesssim H^{3/2-m}\norm c_{\ell^2},\quad m\le3 .
\end{equation}
Let $m_H$ take means on cubes of side $H$ centered at $Hj$. With
the difference operator
\[
 (\Delta_H c)_j=H^{-2}\sum_{d=1}^3(c_{j+e_d}-2c_j+c_{j-e_d})
\]
define the quasi-interpolant
\begin{equation}\label{eq:quasi}
 Q_H w=R_H(I-\tfrac5{24}H^2\Delta_H)m_Hw .
\end{equation}
Then $Q_H$ is local, $L^2$-stable, exact on quadratics and commutes
with coordinate reflections through zero. For $s=1,2$,
\begin{equation}\label{eq:Fourier}
 \sum_{\ell\ge0} H_\ell^{-2s}\norm{(I-Q_{H_\ell})w}_{\R^3}^2
 \lesssim |w|_{s,\R^3}^2,\qquad w\in H^s(\R^3).
\end{equation}
\end{lemma}
\begin{proof}
Splitting each interval indicator into two halves gives
\begin{equation}\label{eq:refine}
 B_3(t)=\sum_{a=-2}^2 b_a B_3(2t-a),\qquad
 (b_{-2},\ldots,b_2)=(1,4,6,4,1)/8 .
\end{equation}
Each child support lies in its parent's. The eightfold convolution
giving the autocorrelation takes values $(2416,1191,120,1)/5040$
at $0,1,2,3$ \cite{deBoor}. Its symbol
$(2176+2376x+480x^2+8x^3)/5040$ increases on $-1\le x=\cos t\le1$.
Parseval and tensorization give the mass bounds. For the derivative
bounds use finite overlap and the $C^2$ formula
\begin{equation}\label{eq:cubic}
 B_3(t)=\big((2-|t|)_+^3-4(1-|t|)_+^3\big)/6 .
\end{equation}
Reflection commutes with \eqref{eq:quasi}. Each coefficient costs
at most $CH^{-3/2}$ times the local norm on a cube of side $3H$,
giving stability by overlap. By \eqref{eq:cubic} the translates
in Figure~\ref{fig:splines}(a) satisfy
$\sum_j j^i B_3(t-j)=1,t,t^2+1/3$ for $i=0,1,2$ respectively.
Averaging and synthesis add $H^2/12$ and $H^2/3$ to a coordinate
square, canceled by the correction. Mixed products follow by
separation. On each enlarged grid cube subtract a quadratic matching
mean derivatives of orders two through zero successively. Three
scaled Poincar\'e inequalities, locality and summation give
$\norm{(I-Q_H)w}_{\R^3}\lesssim H^3|w|_{3,\R^3}$
as in \cite{BH,BS}.

Split the continuous Fourier transform at $|\xi|=H^{-1}$ separately
for each level. Apply the last estimate to the low part and stability
to the high part before squaring. Plancherel bounds the resulting
sum by the integral of $C|\widehat w(\xi)|^2$ times
\begin{equation}\label{eq:geom}
 |\xi|^6\sum_{H_\ell\le|\xi|^{-1}}H_\ell^{6-2s}
 +\sum_{H_\ell>|\xi|^{-1}}H_\ell^{-2s}\lesssim|\xi|^{2s}.
\end{equation}
Both series are geometric. No invariance under arbitrary shifts is needed.
\end{proof}

\subsection{Splines satisfying the boundary conditions}
Retain volume splines $\Psi^0_{H,j}=\Phi_{H,j}$ with
$H(j+(-2,2)^3)\subset\Om$. Contraction about the center followed
by mollification gives $H^2_0(\Om)$ membership even if the closed cube
touches $\Ga$.

For $k=2$ attach coordinates $(y,t)$ to each face $F_i$, with
$t$ positive inward. For $j=(j',m)$, $m\ge1$, write $j^*=(j',-m)$
and define on $\Om$
\begin{equation}\label{eq:odd}
 \Psi_{H,j}^i(y,t)=
 \begin{cases}
 \Phi_{H,j}(y,t)-\Phi_{H,j^*}(y,t),&t>0,\\
 0,&t\le0 .
 \end{cases}
\end{equation}
With $U$ the interior of the union of the two closed support cubes, require
\begin{equation}\label{eq:admissible}
 U\cap\{t>0\}\subset\Om,\qquad U\cap\{t=0\}\subset F_i .
\end{equation}
At $m=2$ the shared open footprint must lie in $F_i$. For $m>2$
the cubes are disjoint. In Figure~\ref{fig:splines}(b,c) the profiles
$B_3(s-2)$ and $B_3(s-1)-B_3(s+1)$, $s=t/H>0$, vanish at zero
with right derivatives 0 and 1. Thus the second retains a normal slope.

\begin{lemma}\label{lem:odd}
Every admitted atom belongs to $V_k\cap H^3(\Om)$. Within each
single chart the estimates \eqref{eq:riesz} hold on $\Om$, with the
same mass constants.
\end{lemma}
\begin{proof}
Oddness gives zero trace on the footprint. There $\Om$ lies
locally on the inward side. Any point of $\Om$ on $t=0$ lies
outside the open footprint, where the two branches match through
order two by endpoint vanishing. Thus integration by parts gives
$H^3(\Om)$ membership. The zero branch in \eqref{eq:odd} excludes
the exterior lobe even if it reenters a nonconvex domain.

Odd extension of the coefficients (zero at $m=0$) doubles their
squared norm. Since the entire inward support is present, the squared
function and derivative norms also double by reflection. Thus
\eqref{eq:riesz} applies even to the overlapping lobes at $m=1$.
\end{proof}

\begin{lemma}\label{lem:synth}
Let $v_\ell=\sum_{i,j}c^i_{\ell j}\Psi^i_{H_\ell,j}$ and
$C_\ell^2=\sum_{i,j}|c^i_{\ell j}|^2$ over any admitted subsets.
For $s=1,2$ one has
\begin{equation}\label{eq:synth}
 \left|\sum_\ell v_\ell\right|_s^2
 \lesssim\sum_\ell H_\ell^{3-2s} C_\ell^2 .
\end{equation}
\end{lemma}
\begin{proof}
Work on $\R^3$ in each chart using odd extension when needed.
For $\ell\le j$,
move one derivative from the finer factor to the coarser in the
order-$s$ inner product. By Cauchy--Schwarz and \eqref{eq:riesz}
the bound is $C2^{\ell-j}(H_\ell^{3/2-s}C_\ell)(H_j^{3/2-s}C_j)$.
Sum by $2ab\le a^2+b^2$ and the geometric series. Restrict to the
physical part and sum over the fixed charts. Applying the estimate to
tails gives convergence by Poincar\'e and Lemma~\ref{lem:Hardy}.
\end{proof}

\subsection{One expansion for both orders}
To reverse \eqref{eq:synth} for both orders, truncate \eqref{eq:quasi}
before differencing. The solver never constructs the collars or Whitney
cubes used to describe this step.

\begin{lemma}\label{prop:trunc}
Let $D$ be bounded and open with $|\partial D|=0$, and let
$w\in H^s(\R^3)$ be supported in $\bar D$. In $Q_{H_\ell}w$ retain
only translates with open support cube contained in $D$ and denote
the resulting approximant by $q_\ell$. Set $q_{-1}=0$. Then
$q_\ell-q_{\ell-1}$ is a combination of retained translates at
level $\ell$ and
\begin{equation}\label{eq:trunc}
 \sum_{\ell\ge0}H_\ell^{-2s}\norm{q_\ell-q_{\ell-1}}_{\R^3}^2
 \lesssim \norm w_{H^s(\R^3)}^2+
 \int_D |w|^2 d_{\partial D}^{-2s},\qquad s=1,2 .
\end{equation}
If the right side is finite then $q_\ell\to w$ in $L^2$.
\end{lemma}
\begin{proof}
The two-scale identity \eqref{eq:refine} preserves support containment,
including contact. For every discarded coefficient its averaging cells
within $D$ lie at distance at most $CH_\ell$ from $\partial D$.
Indeed a point of its support cube is outside $D$ and the stencil has
bounded diameter in units of $H_\ell$. By the local coefficient bound
and finite overlap,
\begin{equation}\label{eq:discard}
 \norm{Q_{H_\ell}w-q_\ell}_{\R^3}^2
 \lesssim\int_{\{x\in D:\ d_{\partial D}(x)\le CH_\ell\}}|w|^2 .
\end{equation}
For fixed $x$ sum $H_\ell^{-2s}$ over precisely this range, obtaining
at most $C d_{\partial D}(x)^{-2s}$. Together with \eqref{eq:Fourier}
this estimates the weighted errors $\norm{w-q_\ell}^2$ and gives the
limit. Write $q_\ell-q_{\ell-1}=(q_\ell-w)+(w-q_{\ell-1})$
for $\ell>0$ and use $H_{\ell-1}=2H_\ell$ and
$\norm{q_0}_{\R^3}\lesssim\norm w_{\R^3}$ by local stability.
\end{proof}

\begin{theorem}\label{thm:analysis}
Every $v\in V_k$ has an expansion $v=\sum_{\ell\ge0}v_\ell$ in the
admissible families with one coefficient array satisfying
\begin{equation}\label{eq:analysis}
 \sum_{\ell\ge0}H_\ell^{3-2s} C_\ell^2\lesssim |v|_s^2
 \quad\text{for both }s=1,2 .
\end{equation}
\end{theorem}
\begin{proof}
For $k=1$ use zero extension in Lemma~\ref{prop:trunc} with $D=\Om$.
Density preserves both seminorms. Poincar\'e and
Lemma~\ref{lem:Hardy} bound the right side of \eqref{eq:trunc}
by $C|v|_s^2$. Use the same differences for both $s$ since
$H_\ell^3 C_\ell^2\lesssim\norm{q_\ell-q_{\ell-1}}_{\R^3}^2$
by \eqref{eq:riesz}.

\begin{figure}[!tb]
\centering
\includegraphics[width=\linewidth]{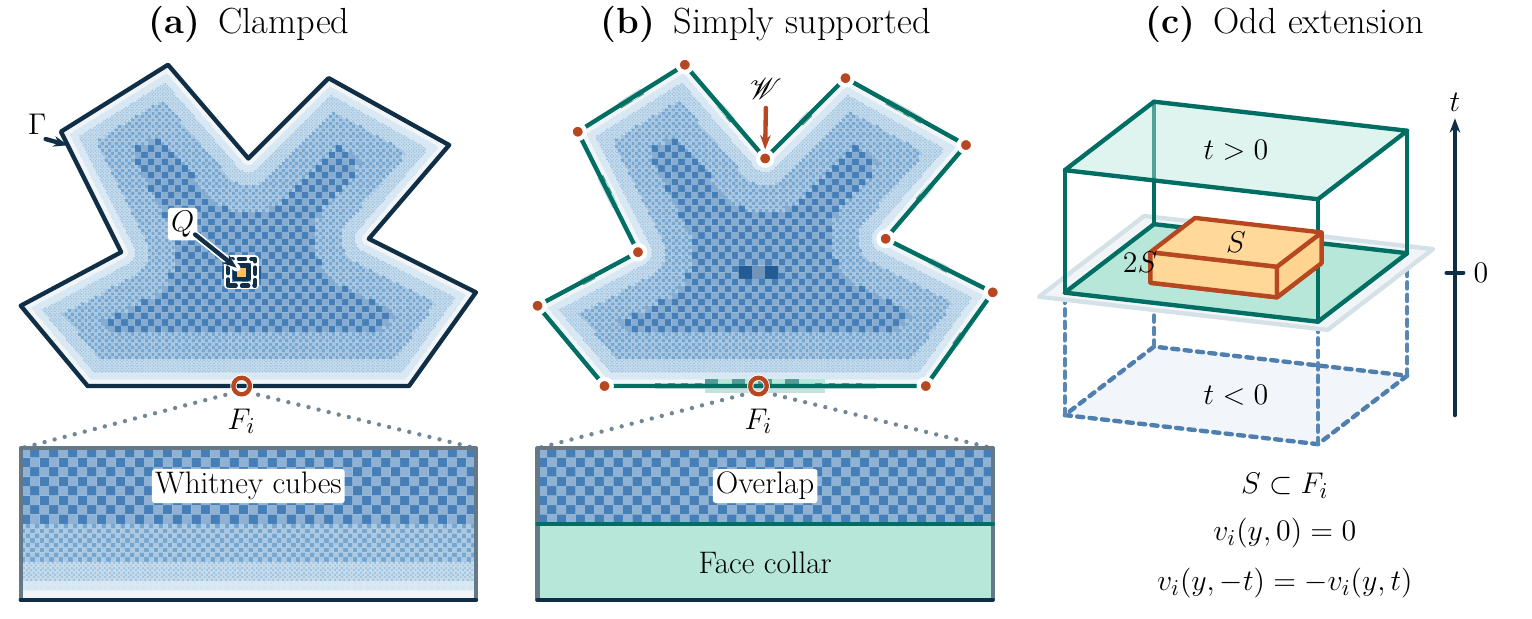}
\caption{Whitney decomposition of a nonconvex prism in section.
At the same point of $F_i$ the insets show (a) cubes shrinking towards
the face and (b) a face collar overlapping the cubes and narrowing
towards the edges (red dots). In (c) the face component $v_i$ extends
oddly across the doubled Whitney square $2S$.}\label{fig:whitney}
\end{figure}

For $k=2$ let $\delta_i$ be the planar distance to the complement of
$F_i$, hence 1-Lipschitz and zero off $F_i$.
For small fixed $a>0$ the collars
\begin{equation}\label{eq:collar}
 D_i=\{(y,t):y\in F_i,\ |t|<a\delta_i(y)\}
\end{equation}
meet $\Om$ precisely on their disjoint positive halves. Indeed,
$\dist(y,\Ga\setminus F_i)\ge c\delta_i(y)$ for $y\in F_i$.
For nearby $z\in\Ga\setminus F_i$, lift the segment between their
projections in a Lipschitz graph box. The resulting path has length
at most $C|z-y|$ and first exits $F_i$ at distance at least $\delta_i(y)$.
A finite cover and boundedness handle all pairs, including distinct
sectors at a vertex. For $a<c/3$ the nearest face is unique and
$d_\W\asymp\delta_i$ in $D_i$. Its boundary lies on the two graphs
$t=\pm a\delta_i(y)$ and has measure zero.

In Figure~\ref{fig:whitney}(a,b) the sides of Whitney cubes $Q$ and
face squares $S$ scale with $d_\Ga$ and $\delta_i$ at their centers,
respectively \cite{Whitney}. The latter can stay large as $t\to0$.
Mollify $\mathbf1_{\{\delta_i>2r\}}$ in the plane at radius $r/2$ and
sum with weights $r$ over dyadic $r>0$. Lipschitz continuity gives
$\rho\asymp\delta_i$ for this sum and $|D^m\rho|\lesssim\delta_i^{1-m}$
on $F_i$ since only $r\asymp\delta_i$ enter the derivatives.
For $y\in F_i$ and $t>0$ set $\chi_i(y,t)=\chi(t/\rho(y))$.
Elsewhere in $\Om$ set $\chi_i=0$. Choose a smooth $\chi$ equal
to one near zero and vanishing above a sufficiently small threshold,
so $t\le a'\delta_i$ on the support for some $a'<a$. Then
$|D^m\chi_i|\lesssim d_\W^{-m}$ for $m=1,2$.

Write $v_i=\chi_i v$ and $v_0=v-\sum_i v_i$. The product rule and
Lemma~\ref{lem:Hardy} give
\begin{equation}\label{eq:chart}
 |v_0|_s^2+\sum_i\big(|v_i|_s^2+\norm{v_i/d_\W^s}^2\big)
 \lesssim |v|_s^2,\qquad s=1,2 .
\end{equation}
Indeed $d_\W\ge d_\Ga$ bounds the first-order cost by
$\norm{v/d_\Ga}$. At order two the cutoff terms and
$|\nabla v_i|/d_\W$ are bounded by
$C(|\nabla v|/d_\W+|v|/d_\W^2)$, also for $i=0$.
Multiply all pieces by the indicator of $\{d_\W>2b\}$ mollified
at radius $b/2$. Its order-$m$ derivatives ($m=1,2$) cost
$O(d_\W^{-m})$ on $b\le d_\W\le4b$ and vanish elsewhere.
The same product bounds on $\{d_\W\le4b\}$ tend to zero by absolute
continuity of the integrals. Hence the cut pieces converge in $H^2$.
The cut $v_0$ has compact support in $\Om$, so $v_0\in H^2_0(\Om)$
and the volume argument applies.

For $i>0$ reflect the cut pieces oddly across $t=0$
(Figure~\ref{fig:whitney}(c)) and extend by zero off $D_i$.
The trace and its tangential derivatives vanish on the plane and
the normal derivative matches by evenness. Thus integration by parts
produces no surface term in the second derivatives. Both squared
seminorms double, also for differences, so the extensions converge in
$H^2(\R^3)$ to the odd extension of $v_i$.
For $|t|\le a'\delta_i(y)$ the functions $a\delta_i(y)\pm t$ are
$\sqrt{1+a^2}$-Lipschitz, whence
$d_{\partial D_i}(y,t)\ge(a-a')\delta_i(y)/\sqrt{1+a^2}$.
Thus \eqref{eq:chart} and Poincar\'e bound the sum of the right
sides in \eqref{eq:trunc} by $C|v|_s^2$ for both $s$. The grid,
stencil and retention rule commute with reflection. Hence each
difference has odd coefficients by \eqref{eq:riesz}. Every retained
pair satisfies \eqref{eq:admissible}, even for $m=2$ since its open
footprint projects into $F_i$. Pair the coefficients as in
\eqref{eq:odd} on the inward half and use zero elsewhere. The mass
bound of Lemma~\ref{lem:odd} gives \eqref{eq:analysis}.
Lemma~\ref{lem:synth} gives $H^2$ convergence to the $L^2$ limit $v$.
\end{proof}

\begin{remark}
Enlarging \eqref{eq:collar} to \eqref{eq:admissible} preserves
\eqref{eq:analysis} and \eqref{eq:synth} for arbitrary dihedral angles.
For tensor products of odd pairs on perpendicular planes the same
mass argument applies if the full positive orthant supports lie in
$\Om$ with open footprints on the respective faces. Each reflection
doubles both squared norms. Traces alone do not ensure mass stability
on clipped supports.
\end{remark}

\section{The second decomposition on graded meshes}\label{sec:work}
To prove \eqref{eq:secondintro} we sample the expansion of
Theorem~\ref{thm:analysis} at mesh vertices. Point evaluation is bounded
on $H^2$ but unbounded on $H^1$ in three dimensions. This forces a local
restriction on the levels.

\subsection{Selection and sampling}\label{sec:sample}
For an atom $\Psi=\Psi^i_{H_\ell,j}$ let $P_\Psi$ be its vector of
values at all interior vertices. Fix $C_a>0$ and retain precisely
\begin{equation}\label{eq:active}
 \A_h=\{\Psi:\ \Psi(z)\ne0\ \text{for some interior vertex }z
                   \text{ with }h_z\le C_a H_\ell\}.
\end{equation}
\begin{figure}[!htbp]
\centering
\includegraphics[width=\linewidth]{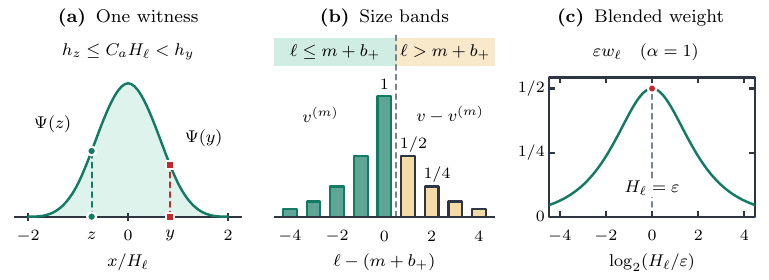}
\caption{A witness and its column (a), level kernels (b), and the normalized weight (c).}\label{fig:sampling}
\end{figure}

In Figure~\ref{fig:sampling}(a) the witness $z$ selects $\Psi$.
Both $\Psi(z)$ and $\Psi(y)$ enter $P_\Psi$ even though $h_y>C_aH_\ell$.
Each vertex qualifies at finitely many levels. The chart and level
remain part of the index even for identical functions. Identify each
nodal vector with the continuous piecewise linear function in $V_{h0}$
having those values. Put
\[
 T_hc=\sum_{\Psi\in\A_h}c_\Psi P_\Psi,\qquad
 M_s(c)^2=\sum_\ell H_\ell^{3-2s}C_\ell^2\quad (s=1,2),
\]
where $C_\ell$ is as in Lemma~\ref{lem:synth}. Use the full
sequence in $M_s$ unless a restriction is specified.

\begin{lemma}\label{lem:sample}
For any coefficients supported on $\A_h$,
\begin{equation}\label{eq:sample}
 J_k(T_hc)\lesssim M_2^2,\qquad |T_hc|_1^2\lesssim M_1^2 .
\end{equation}
\end{lemma}
\begin{proof}
Write $v=\sum_\ell v_\ell$ and let $I_h$ denote nodal interpolation.
Scaling the embedding $H^2\hookrightarrow C^0$ gives
\begin{equation}\label{eq:point}
 |u(z)|^2\lesssim h_T^{-3}\norm u_T^2+h_T |u|_{2,T}^2
 \quad(z\in T).
\end{equation}
Indeed on the unit element subtract the affine $l$ matching mean
value and mean gradient. Then $\norm{u-l}_{H^2}\lesssim |u|_2$ and
$\norm l_{H^1}\lesssim\norm l\le\norm u+C|u|_2$.
Interpolating the remainder gives
$h_T^{-1}|v-I_hv|_{1,T}\lesssim |v|_{2,T}$.
The scaled trace bound
$\norm q_F^2\lesssim h_T^{-1}\norm q_T^2+h_T|q|_{1,T}^2$
follows by integrating $\nabla\cdot((x-x_{\rm opp})q^2)$ from the
opposite vertex. Apply it to the gradient error. Since $\nabla v$
matches on interior faces and vanishes on clamped faces,
$J_k(I_hv)\lesssim |v|_2^2$. Now apply \eqref{eq:synth}.

For the first order estimate group elements in bands
$\T_m=\{T:H_m/2<h_T\le H_m\}$, extending the widths to negative $m$
if needed. If an active level contributes at a vertex of $T$, that
vertex is within $4\sqrt3 H_\ell$ of its witness in \eqref{eq:active}.
By \eqref{eq:g}, $H_m/2<h_T\le C H_\ell$ with $C$ depending only on
$\Om,\gamma,C_a$. Choose a fixed integer $b_+$ with $2^{b_+}\ge2C$.
Then $\ell\le m+b_+$, so $v^{(m)}=\sum_{\ell\le m+b_+}v_\ell$ agrees
with $v$ at all vertices of $T\in\T_m$, even if the tail is nonzero
inside $T$.

For any fixed integer shift $\nu$ write
$v^{(m)}_\nu=\sum_{0\le\ell\le m+\nu}v_\ell$, with empty sums zero.
For both the full and the selected arrays,
\begin{equation}\label{eq:bands}
 \sum_m\left(H_m^{-2}\norm{v-v^{(m)}_\nu}^2+
                    H_m^2 |v^{(m)}_\nu|_2^2\right)\lesssim M_1^2,
\end{equation}
with a constant allowed to depend on $\nu$.
Indeed \eqref{eq:riesz} bounds the two unsquared terms by convolutions
of $H_\ell^{1/2}C_\ell$ (zero for $\ell<0$) with $2^{m-\ell}$ for
$\ell>m+\nu$ and $2^{\ell-m}$ otherwise (Figure~\ref{fig:sampling}(b)).
The respective kernel sums are $2^{-\nu}$ and $2^{1+\nu}$.
Young's inequality gives \eqref{eq:bands} independently of the number of bands.

For $v^{(m)}=v^{(m)}_{b_+}$ subtract the mean of $v$ over $T$ before
applying \eqref{eq:point}. Scaling the linear interpolant and using
Poincar\'e gives
\begin{equation}\label{eq:localband}
 |I_hv^{(m)}|_{1,T}^2\lesssim
 |v|_{1,T}^2+h_T^{-2}\norm{v-v^{(m)}}_T^2+h_T^2|v^{(m)}|_{2,T}^2 .
\end{equation}
Since $I_hv^{(m)}=T_hc$ on $T$, sum first within each band and then
apply \eqref{eq:bands} with $\nu=b_+$ and \eqref{eq:synth}.
\end{proof}

\subsection{Approximation by the selected splines}
\begin{lemma}\label{lem:tail}
For $p\in V_{h0}$ take $v$ from Lemma~\ref{lem:recon}, its coefficients
from Theorem~\ref{thm:analysis}, and restrict the coefficients to
$\A_h$, denoting the result by $c_h$. Then
\begin{equation}\label{eq:tail}
 \sum_T h_T^{-2s}\norm{p-T_hc_h}_T^2\lesssim
 \begin{cases}|p|_1^2,&s=1,\\ J_k(p),&s=2.\end{cases}
\end{equation}
\end{lemma}
\begin{proof}
For $s=2$, affine scaling and \eqref{eq:point} give
\[
 h_T^{-4}\norm{p-I_hv}_T^2\lesssim
 h_T^{-1}\sum_{z\in T}|(p-v)(z)|^2
 \lesssim h_T^{-4}\norm{p-v}_T^2+|v|_{2,T}^2 .
\]
Sum by \eqref{eq:R2}. The expansion converges nodally in view of
$H^2$ convergence. At a vertex $z$ an omitted nonzero term requires
$H_\ell<h_z/C_a$. At each level only boundedly many terms touch $z$.
Writing $e_z$ for the omitted sum, Cauchy--Schwarz with the summable
weights $H_\ell/h_z$ gives
\begin{equation}\label{eq:omitted}
 h_z^{-1}|e_z|^2\lesssim
 \sum_{\ell:\ H_\ell<h_z/C_a} H_\ell^{-1}
 \sum_{\substack{\Psi\ {\rm omitted\ at}\ \ell\\\Psi(z)\ne0}}|c_\Psi|^2 .
\end{equation}
The hat Lipschitz bound separates each such $z$ from all other
vertices by $ch_z>cC_aH_\ell$. Disjoint balls of radius $c'H_\ell$
in an enlarged support box bound their number per atom. By bounded
star size and \eqref{eq:omitted},
$\sum_T h_T^{-4}\norm{I_hv-T_hc_h}_T^2\lesssim
\sum_z h_z^{-1}|e_z|^2\lesssim M_2(c)^2\lesssim J_k(p)$
for the full array $c$, using \eqref{eq:analysis} and \eqref{eq:R2}.

For $s=1$ take the prefix of the \emph{full} expansion with
$b_-\le b_+$ fixed so that $2^{-b_-}C_a\ge1$, allowing $b_-<0$.
At each interior vertex $z$ of $T\in\T_m$,
$h_z\le h_T\le H_m\le C_aH_\ell$ for $\ell\le m+b_-$. Thus
\eqref{eq:active} retains every nonzero vertex contribution through
level $m+b_-$, and all atoms vanish at boundary vertices.
Equation~\eqref{eq:point} bounds
$h_T^{-2}\norm{p-I_hv^{(m)}_{b_-}}_T^2$ by
\[
 C\big(h_T^{-2}\norm{p-v}_T^2+h_T^{-2}\norm{v-v^{(m)}_{b_-}}_T^2
                    +h_T^2|v^{(m)}_{b_-}|_{2,T}^2\big).
\]
Sum using \eqref{eq:R1} and \eqref{eq:bands} for the full expansion
with $\nu=b_-$, then use \eqref{eq:analysis} at $s=1$.
By the witness argument in Lemma~\ref{lem:sample}, all further
retained contributions at these vertices lie in the fixed band
$m+b_-<\ell\le m+b_+$. Hence
$2^{-b_+}h_T\le H_\ell\le 2^{-b_-}h_T$, so $H_\ell\asymp h_T$.
There are at most $b_+-b_-$ such levels, with bounded overlap per
level. Affine scaling and Cauchy--Schwarz bound
$h_T^{-2}\norm{T_hc_h-I_hv^{(m)}_{b_-}}_T^2$ by $C h_T$ times the sum
of the squared coefficients of these contributions. Here
$h_z\asymp h_T\asymp H_\ell$, so the same packing argument and bounded
star size charge each coefficient only $O(1)$ times. The total is
bounded by $C\sum_\ell H_\ell C_\ell^2\lesssim |p|_1^2$ by
\eqref{eq:analysis} and \eqref{eq:R1}.
\end{proof}

\subsection{A stable splitting of the jump and Dirichlet energies}
\begin{theorem}\label{thm:split2}
For $p\in V_{h0}$, $k=1,2$ and $(\ep,\alpha)\in\mathcal P$ we have
\begin{equation}\label{eq:nodalmin}
 \E(p)\asymp\min_c\left\{\D(p-T_hc)+
       \sum_{\ell\ge0}(\ep^2/H_\ell+\alpha H_\ell)C_\ell^2\right\},
\end{equation}
where the coefficients are supported on $\A_h$. The constants are
independent of the mesh and the two weights $\ep^2,\alpha$.
\end{theorem}
\begin{proof}
For $q=p-T_hc$ inverse scaling on the elements adjacent to each face
gives $J_k(q)\lesssim\sum_T h_T^{-4}\norm q_T^2$.
Likewise $|q|_1^2\lesssim\sum_T h_T^{-2}\norm q_T^2$. Hence by
Lemma~\ref{lem:sample} every competitor satisfies
\[
 \E(p)\lesssim\D(q)+\ep^2M_2(c)^2+\alpha M_1(c)^2.
\]
Conversely restrict the single array of Lemma~\ref{lem:tail}
to $\A_h$. This can only decrease both coefficient costs. By
\eqref{eq:analysis}, \eqref{eq:R2} and \eqref{eq:R1},
$M_2(c_h)^2\lesssim |v|_2^2\lesssim J_k(p)$ and
$M_1(c_h)^2\lesssim |v|_1^2\lesssim |p|_1^2$.
Weighting the two remainder estimates of Lemma~\ref{lem:tail} by
$\ep^2$ and $\alpha$ bounds $\D(p-T_hc_h)$ by the same energy.
\end{proof}

The cost of a coefficient is now explicit. For each interior vertex
$z$ and each selected spline $\Psi$ of level $\ell$ set
\begin{equation}\label{eq:weight}
 (D_0)_{zz}=\sum_{T\ni z}|T|d_T,\qquad
 W_{\Psi\Psi}=w_\ell=\frac{H_\ell}{\ep^2+\alpha H_\ell^2},
\end{equation}
with $D_0,W$ diagonal. For $\alpha=1$, $\ep>0$ the continuous weight peaks
at $H=\ep$ (Figure~\ref{fig:sampling}(c)). Pure bending and the Poisson
limit give $H_\ell$ and $H_\ell^{-1}$, respectively.

\begin{corollary}\label{thm:aux}
The auxiliary inverse
\begin{equation}\label{eq:aux}
 \mathcal B=D_0^{-1}+T_hWT_h^T\asymp G^{-1}
\end{equation}
retains this equivalence under fixed positive multipliers on the
nodal term and on each chart.
\end{corollary}
\begin{proof}
The affine mass formula gives $q^TD_0q\asymp\D(q)$. Apply
\eqref{eq:inf} with $(I,T_h)$ and $\diag(D_0^{-1},W)$ and use
\eqref{eq:nodalmin}. Positivity bounds the effect of rescaling by
the smallest and largest multipliers.
\end{proof}

\section{Optimal preconditioners and linear complexity}\label{sec:solver}
\subsection{Matrix representation}
With $R$ from Lemma~\ref{lem:diag} and any fixed multipliers absorbed
in \eqref{eq:aux}, Corollary~\ref{cor:assembly} gives
\begin{equation}\label{eq:add}
 B=R+PD_0^{-1}P^T+PT_hWT_h^TP^T .
\end{equation}
For a fixed linear correction $S$ the symmetric variant is
\begin{equation}\label{eq:B}
 B=S+(I-SA)P\mathcal B P^T(I-AS),\qquad
 S=S^T,\quad D^{-1}\lesssim S\lesssim A^{-1}.
\end{equation}
For a residual $r$ compute $u=Sr$, $v=P\mathcal B P^T(r-Au)$ and
$Br=u+v-SAv$. We may take $S=R$ or use the following block correction.

\begin{lemma}\label{prop:patch}
Cover the coordinates by nonempty blocks of size $\le n_*$ and
multiplicity $\le m_*$, both bounds fixed. A zero-start forward sweep of exact block corrections followed by the
reverse sweep gives $R_*\asymp D^{-1}$. For any fixed nonzero $u$
formed in linear work,
\begin{equation}\label{eq:patch}
 S=R_*+u(u^TAu)^{-1}u^T
\end{equation}
satisfies the bounds in \eqref{eq:B} with constants depending also on $n_*,m_*$.
\end{lemma}
\begin{proof}
Extend a block vector $w$ by zero. Its coordinates touch at most
$C(\gamma)n_*$ elements. In each face-connected component $U$ of
these elements all diameters are comparable to $d=\max_{T\subset U}h_T$.
For $T\subset U$, an edge $e$ and a face $F$ of $T$, polynomial scaling
gives, with bars denoting means,
\[
 \norm{w-\bar w_e}_T\lesssim d|w|_{1,T},\qquad
 \norm{\nabla w-\overline{\nabla w}_F}_T\lesssim d|w|_{2,T}.
\]
On a shared face the two sides agree in the edge means and in the
mean gradient by \eqref{eq:flux}. For $f=w$ or $\nabla w$, comparison with the common mean therefore
bounds $\norm f_T$ by $C(\norm f_K+d|f|_{1,T}+d|f|_{1,K})$
on adjacent $T,K$. Start at a face adjoining a zero
element and iterate along bounded chains. If $U$ fills $\Om$, start
with a zero boundary edge mean. For two boundary faces with
nonparallel normals, let $g_i$ be their gradient means. Propagating
$\nabla w-g_1$ between the faces and scaling the second trace gives
$d^{3/2}|g_2-g_1|\lesssim d|w|_{2,U,h}$. This controls $d^{3/2}|g_1|$
since the means lie on independent normal lines. Thus
$\norm w_U\lesssim d|w|_{1,U,h}\lesssim d^2|w|_{2,U,h}$.
Summing separately at both orders gives $\norm w_D^2\lesssim\norm w_A^2$
by \eqref{eq:diagonal} and \eqref{eq:coercive}. The converse is global.

For right side $b$ let $d_i$ denote the embedded forward corrections
and $y=\sum_i d_i$. The forward error map $E$ is a product of
complementary energy projections. The symmetric sweep has error map
$E^*E$, so telescoping the forward energy decrease gives
\begin{equation}\label{eq:sweep}
 b^TR_*b=2b^Ty-y^TAy=\sum_i\norm{d_i}_A^2 .
\end{equation}
By multiplicity and the block comparison,
$\norm y_D^2\le m_*\sum_i\norm{d_i}_D^2\lesssim m_*\sum_i\norm{d_i}_A^2$.
Cauchy--Schwarz in \eqref{eq:sweep} gives the upper bound for $R_*$.
For each row choose one block $i$ containing its index. In this row
$b$ agrees with $A\sum_{j\le i}d_j$. Each row and column of
$D^{-1/2}AD^{-1/2}$ has at most $C(\gamma)$ nonzero entries of
modulus at most one, and each coordinate occurs in at most $m_*$
corrections. Cauchy--Schwarz in each row and summation by columns give
$\norm b_{D^{-1}}^2\lesssim m_*\sum_i\norm{d_i}_D^2
\lesssim m_*\sum_i\norm{d_i}_A^2$, proving the lower bound.
The rank-one term lies between zero and $A^{-1}$ by Cauchy--Schwarz.
Use $D^{-1}\lesssim A^{-1}$ from \eqref{eq:diagonal}.
\end{proof}

\subsection{Linear-work realization on sparse dyadic trees}\label{sec:cascade}
We count real arithmetic, square roots, comparisons and indexed array
operations at unit cost. We retain duplicate columns. Input consists of
vertex coordinates, element connectivity and a fixed triangulation and
frame for each geometric face. Count vertex stars
and fill incidence arrays by prefix sums. Each vertex then has a
bounded list of incident elements by Lemma~\ref{lem:scale}.

\begin{figure}[!htbp]
\centering
\includegraphics[width=\linewidth]{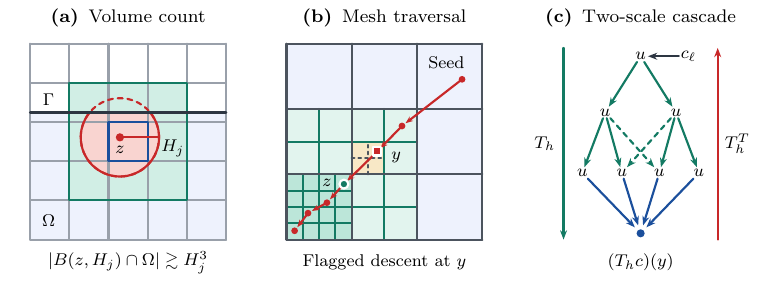}
\caption{The volume count (a), traversal along mesh edges (b), and the two-scale cascade (c).}\label{fig:tree}
\end{figure}

\begin{lemma}\label{lem:pack}
Take the union over $\ell$ of cells of side $H_\ell$ containing a
vertex with $h_z\le C H_\ell$, their ancestors and a fixed number of
neighbor rings at each scale. Write $\mathcal C_j$ for its level-$j$ cells.
Then
\begin{equation}\label{eq:packing}
 \sum_{j\ge0}\#\mathcal C_j\lesssim
 \int_\Om g(x)^{-3}\,dx\lesssim \sum_{T\in\T}|T|h_T^{-3}\lesssim N .
\end{equation}
In particular $\#\A_h\lesssim N$.
\end{lemma}
\begin{proof}
Each level-$j$ cell, including exterior neighbors, is within $CH_j$
of an original witness $z$ with $h_z\lesssim H_j$ since the witness cell's ancestor
at level $j$ contains $z$ (Figure~\ref{fig:tree}(a)). Charge it to
$B(z,H_j)\cap\Om$, of volume at least $cH_j^3$ by the cone condition
and fixed $H_0$. Lattice packing bounds overlap at each level, and
\eqref{eq:g} gives $g\lesssim H_j$ on each ball in $\Om$. Thus
\[
 \sum_j\#\mathcal C_j\lesssim
 \int_\Om\sum_{j:\,H_j\gtrsim g(x)}H_j^{-3}\,dx .
\]
The series is geometric. Each occupied cell supplies at most $4^3$
candidate centers per chart, giving the last assertion.
\end{proof}

\begin{lemma}\label{lem:tree}
The set \eqref{eq:active} and terminal evaluation cells for all
interior vertices can be constructed deterministically in $O(N)$ work
and storage, without rounding coordinates to grid indices.
\end{lemma}
\begin{proof}
Use half-open cells with centers of translates at lower corners,
starting with $10^3$ roots on $[-5H_0,5H_0)^3$. Store corner, width,
parent, first child and six face neighbors. On splitting, link siblings
and children of split neighbors reciprocally. Three midplane comparisons
select the child. Rings use the maximum norm on cell offsets.

To complete a cell on a vertex path supply its two-ring and
mark it complete. The root padding suffices by the choice of $H_0$.
Ascend to the first completed ancestor, then on descent split
each parent's $3^3$ block as needed. In each coordinate the six
children span the two-ring of either central child. Only path cells
request completion.

For every vertex $z$ seek the last level with $h_z\le C_aH_\ell$.
If none qualifies, use the root without marking occupancy. Either way
the terminal width is comparable to $h_z$ since $H_0,C_a$ are fixed.
Start at a vertex of a largest element. The initial descent costs
$O(1+\log N)$ since $h_z\asymp h_{\max}\gtrsim N^{-1/3}$.
Traverse the mesh edges breadth first. For a new vertex the edge length
and both terminal widths are comparable by Lemma~\ref{lem:scale}.
Thus doubling or halving finds the new width in bounded work.

Ascend the predecessor's path until the width is at least the target
and the one-ring contains the new vertex, or reach a root. Move by
neighbor links to its cell (search the fixed roots if necessary),
complete it and descend, completing each child. A width exceeding the edge length
suffices for the one-ring test, so the ascent and descent have bounded
length. Each completed path cell has a vertex with $h_z\lesssim H_\ell$.
All siblings and neighbors created lie within fixed rings of such paths.
 
Propagate eligible interior vertex occupancy from terminals to
ancestors in reverse creation order. Ignore $t\le0$ on face charts.
Store only attained masks (eight bits per cell). A point with
relative coordinates $s\in[0,1)^3$ contributes the mask
$\{i:s_i>0\}$. On ascent add upper-child directions to each mask
separately. A center at offset $d\in\{-1,0,1,2\}^3$ from the lower
corner has a witness precisely when some mask contains all $i$
with $d_i=2$, since $|s-d|_\infty<2$ is required. For odd pairs
require a positive normal index. The inward lobe strictly dominates
on its open positive support by \eqref{eq:cubic}. Mark the corresponding
centers once and test admissibility.

Test the open volume cube or, in \eqref{eq:admissible}, only the
open box $U\cap\{t>0\}$. It contains the witness, so containment is
equivalent to missing every boundary triangle. For $m=1,2$ also test
the open footprint for center membership in $F_i$ and disjointness
from all other closed faces. Since
$\partial F_i\subset\bigcup_{r\ne i}\bar F_r$ after suppressing coplanar
subdivisions, connectedness of the open rectangle then implies
$U\cap\{t=0\}\subset F_i$. Project onto coordinate
axes, the triangle normal and nonzero cross products of triangle
edges with coordinate axes. For projected box center $c$, radius $r$ and triangle interval
$[l,u]$, separation means
\begin{equation}\label{eq:sat}
 c+r\le l\ \text{or}\ c-r\ge u\quad(r>0),\qquad
 c\notin[l,u]\quad(r=0).
\end{equation}
For closed bodies the sum of the triangle and centered box has facet
normals from summand facets or nonparallel edge pairs. The axes include
the plane and in-plane edge normals for coplanar polygons. Shrink
positive widths infinitesimally to obtain \eqref{eq:sat}. The fixed
face triangulations give $O(1)$ cost per test.

Flag each parent of an occupied child and its two-ring. From each
terminal, while its cell is flagged, split as needed and complete the child
containing the evaluation point $y$ (Figure~\ref{fig:tree}(b)).
If a finer level $j>\ell$ contributes there, its witness $z$ satisfies
$|y-z|_\infty<4H_j\le2H_\ell$. Its level-$(\ell+1)$ cell is occupied,
so the current cell is flagged. Conversely every flag encountered
gives a witness with $h_z\lesssim H_\ell$ and $|y-z|\lesssim H_\ell$.
Thus $h_y\lesssim H_\ell$ by \eqref{eq:g}. Since the initial width
is comparable to $h_y$, only $O(1)$ extra descents per vertex occur.

With $V$ vertices there are $R=O(V+1+\log N)$ external completion
requests, including extra descents. Charge the stop at the first
completed ancestor to the request and each earlier visit to the cell
completed on return, once per cell (at most $3^3$ splits).
Including padding, \eqref{eq:packing} bounds the cell count $M$ by
$CN$. Total completion work is therefore $O(R+M)=O(N)$.
\end{proof}

\subsection{Applying the transfer and its transpose}
A coarse spline may meet $O(N)$ vertices, so counting splines
alone does not bound the cost of $T_h$. Mark each terminal's $4^3$
stencil and propagate marks in decreasing depth, visiting each
marked center once (Figure~\ref{fig:tree}(c)). Group cells by depth
using counts and prefix sums. The depth cannot exceed the cell count.

For $q=2p+r$, $r\in\{0,1\}^3$, the parent offsets $i$ satisfy
$|r-2i|_\infty\le2$. In one coordinate both child stencils
$[2a-1,2a+2]$ and $[2a,2a+3]$ require only parents in $[a-1,a+2]$.
Thus all dependencies belong to stencils of completed ancestors.
The addresses come from parent and neighbor links and the child
ordinal $r$, without storing large grid indices. Keep marked intermediate
centers even when their input $c_{\ell,q}$ is zero. In increasing depth set
\begin{equation}\label{eq:prolong}
 u_{\ell,q}=c_{\ell,q}+
 \sum_{i:\,|r-2i|_\infty\le2}
 \left(\prod_{d=1}^3 b_{r_d-2i_d}\right) u_{\ell-1,p+i},
 \qquad u_{-1}=0 .
\end{equation}
For face charts skip $t\le0$. At $t>0$ fold any negative terminal
index into its positive mate with opposite sign. Positive normal
indices require only nonnegative parents, with plane coefficient
zero. Thus \eqref{eq:refine} gives the partial sum through the terminal
level, and Lemma~\ref{lem:tree} excludes any finer contribution.
Write $F$ for the strictly lower triangular parent contribution in
\eqref{eq:prolong}, $I_a$ for injection of active inputs and $E_t$
for signed terminal sampling. Then $T_h=E_t(I-F)^{-1}I_a$.
Thus $T_h^T=I_a^T(I-F^T)^{-1}E_t^T$ scatters the same signed factors
and accumulates along transposed links in decreasing depth.
There are at most $27$ links per center and $64$ terminal entries per
vertex per chart. Lemma~\ref{lem:pack} gives $O(N)$ work and storage.

\Needspace{16\baselineskip}
\subsection{Spectral bounds and work}
\begin{theorem}\label{thm:main}
For either boundary condition, all $(\ep,\alpha)\in\mathcal P$ and
the meshes of section~\ref{sec:model}, assume
$(1+\eta)C_t\le\sigma_0\le\overline{\sigma}$ with fixed $\eta>0$ and
$\overline{\sigma}<\infty$ whenever $\alpha=1$.
Both \eqref{eq:add} and \eqref{eq:B} are symmetric positive definite
and satisfy $cA^{-1}\le B\le CA^{-1}$. The constants $c,C>0$ depend only on
$\Om,\gamma$, the fixed auxiliary parameters including the nodal and chart
multipliers, the relaxation bounds and, when $\alpha=1$, on
$\eta,\overline{\sigma}$.
Setup, storage and application cost deterministic $O(N)$, assuming
the same for $S$ in \eqref{eq:B}. Given the load, in exact arithmetic
the energy error after $m$ preconditioned conjugate gradient steps
satisfies, with $\kappa=C/c$,
\begin{equation}\label{eq:pcg}
 \norm{e_m}_A\le 2\left(\frac{\sqrt\kappa-1}{\sqrt\kappa+1}\right)^m
 \norm{e_0}_A .
\end{equation}
Thus any fixed relative energy reduction has linear work.
\end{theorem}
\begin{proof}
Corollaries~\ref{thm:aux} and~\ref{cor:assembly} place the spectrum
of $B^{1/2}AB^{1/2}$ in $[c,C]$. The degree-$m$ Chebyshev polynomial
on this interval, normalized at zero, gives \eqref{eq:pcg} by CG
minimization.

Group edges and faces by least vertex in the bounded incidence lists
of Section~\ref{sec:cascade}. Fixed-cost quadrature and bounded row
scans give $A,P,D_0$, transposes and triangular parts in $O(N)$ work.
Given the blocks, Lemma~\ref{prop:patch} uses at most $m_*\dim M_{h,k}$
bounded solves per sweep and one rank-one update. Lemmas~\ref{lem:pack}
and~\ref{lem:tree} and \eqref{eq:prolong} cover weights and both transfers.
Each step thus costs $O(N)$, with step count bounded by \eqref{eq:pcg}.
\end{proof}

\section{Numerical experiments}\label{sec:num}
\subsection{Problem and measurements}
Remove $[0,1]^3$ and $\overline{\mathcal Q}\times[-1,1]$ from $(-1,1)^3$.
The square $\mathcal Q$ has cyclic corners $Y_i$ given by $(-25,-15)$,
$(-49,-25)$, $(-39,-49)$ and $(-15,-39)$ in units of $1/64$.
The domain has 13 faces, seven reentrant edge chains and one handle.

For even $n\ge4$ use Kuhn meshes of spacing $1/n$ in five octants.
Join corresponding corners of $[-1,0]^2$ and $\overline{\mathcal Q}$
counterclockwise from $(0,0)$ and $Y_0$. In each quadrilateral join both
inner corners to the outer edge midpoint. Divide each triangle into
$(n/2)^2$ congruent triangles, extrude over $2n$ equal layers and split
each prism lexicographically as in Proposition~\ref{prop:cube}.
At $0$ and $(Y_i,0)$ insert $L$ shells of ratio $1/2$ in lexicographic
ray order. Each shell adds three tetrahedra per initial star element
($18+4\cdot16=82$), giving
\[
 N=48n^3+246L,\qquad h_{\max}=\sqrt3/n,\qquad
 h_{\min}=5\sqrt{17}\,2^{-L}/(16n).
\]
The two planar orientations and repeated stars give all shapes already
at $n=4,L=1$. We find $h_T/\rho_T<27.81$ and $C_t<88.57$,
so $\sigma_0=111$ allows $\eta=1/4$. Pure bending (BH) omits the penalty.
\begin{figure}[!tbp]
\centering
\includegraphics[width=.92\linewidth]{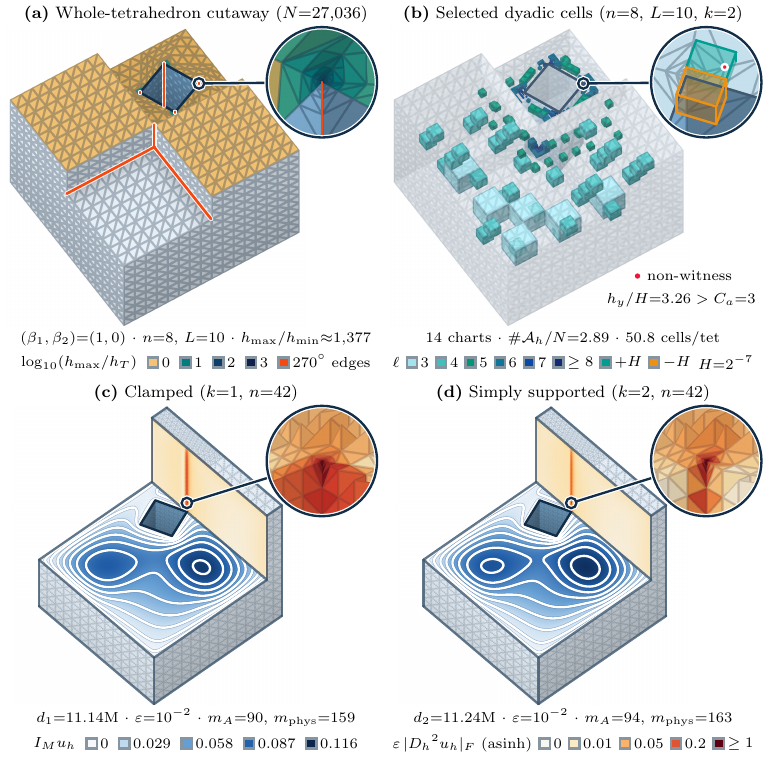}
\caption{Mesh and spline cells at $n=8$ (a,b). Deflection and weighted
curvature at $n=42$, $\ep=10^{-2}$ for clamping (c) and simple support
(d). All panels use $L=10$. Here $\beta_1$ and $\beta_2$ denote the
first and second Betti numbers.}\label{fig:showcase}
\end{figure}

In \eqref{eq:B} use one symmetric Gauss--Seidel (SGS) sweep, $H_0=2$,
$C_a=3$ and fixed nodal, volume and per-face multipliers
$(0.00025,0.07,0.004)$. Of three triples tested at $C_a=3$ with
$k=2$, $n=4,8$, $L=10$ and tolerance $10^{-5}$, this one gave the
smallest worst iteration count over BH and Poisson (116 versus 131
and 120). Figure~\ref{fig:showcase}(c,d) shows $I_Mu_h$ at $x_3=-0.16$
and $\ep|D_h^2u_h|_F$ (Frobenius norm) at $x_1=-49/64-1/(256\cdot42)$.
The curvature scale ends at one. The maxima on the vertical section are
$3.03$ and $17.04$ for clamping and simple support, respectively.

Start PCG at zero with $\tau=10^{-8}$. Integrate
$f=1+\tfrac12\cos(\pi x_1)\sin(\pi x_2)+0.3x_3$ by seven-point Gaussian
quadrature in each Duffy coordinate. For $r_m=b-Ax_m$ let $m_B,m_2$
and $m_{\rm phys}$ denote the first verified steps at which
$\zeta_B=\norm{r_m}_B/\norm b_B$, $\zeta_2=\norm{r_m}_2/\norm b_2$
(Euclidean), or both, respectively, are at most $\tau$.
Recompute $r_m$ every 32 steps, at prospective crossings ($1.02\tau$)
and at termination. Near acceptance use the larger Euclidean residual
of ordinary and compensated summation for both tests. A gap from the
recursion above $0.1\max(\zeta_2,\tau)\norm b_2$ triggers replacement
and restart. For \eqref{eq:pcg} separately take $b=Au^*$ with
$u^*=D^{-1/2}\xi$, $\xi$ standard Gaussian (seed 123). Record the first
$m_A$ with verified $\norm{x_m-u^*}_A\le\tau\norm{u^*}_A$.

The baseline uses one pinned AMD EPYC 9654 core. Total time includes
double-precision assembly, load, setup, system formation and physical
PCG through $m_{\rm phys}$. Matched times $T_{\rm match}$ stop at $m_2$
for every method. Mesh generation, warm-up, spectra, application probes
and the energy test are excluded. We order shuffled data (seed 123)
geometrically. The code recovers an integer lattice, uses finest-level
addresses and merges identical axial translates by dictionary lookup
after counting them. The deterministic bound in Section~\ref{sec:solver}
uses neighbor links and keeps all copies.

\subsection{Experiment I. Mesh refinement and cost}
Fix $L=10$ ($h_{\max}/h_{\min}\approx1377$) and increase $n$ from
4 to 60, reaching $10{,}370{,}460$ tetrahedra. Write $d_k=\dim M_{h,k}$.
\begin{figure}[!htbp]
\centering
\includegraphics[width=\linewidth]{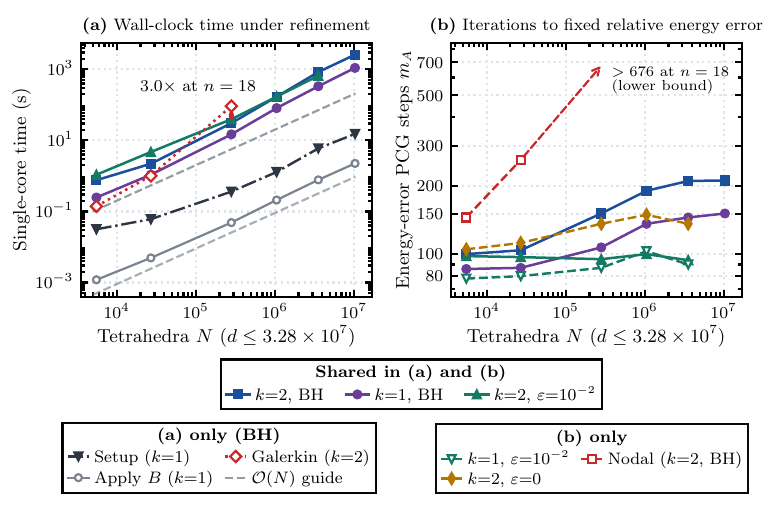}
\caption{Baseline with level scans. Matched physical times, setup and
one application (a). PCG steps to fixed relative energy error (b).}\label{fig:scaling}
\end{figure}

\begin{table}[!htbp]
\caption{Pure bending at $L=10$ on EPYC 9654. Times are in seconds. Above, the baseline scan. Below, paired measurements with the same mesh and weights for both searches.}\label{tab:scaling}
\centering\small\setlength{\tabcolsep}{2pt}
\begin{tabular*}{\linewidth}{@{\extracolsep{\fill}}rrrrrrrrrr@{}}
\toprule
$n$ & $k$ & $d_k$ & $\#\A_h/N$ & Cells/$N$ & $m_A$ & $m_B$ & $m_{\rm phys}$ & Setup & Total \\
\midrule
8 & 1 & 80,314 & 0.283 & 3.91 & 87 & 114 & 131 & 0.06057 & 1.081 \\
8 & 2 & 84,626 & 2.890 & 50.84 & 104 & 140 & 169 & 0.6066 & 2.201 \\
18 & 1 & 870,154 & 0.227 & 0.90 & 107 & 164 & 195 & 0.3611 & 14.82 \\
18 & 2 & 889,546 & 2.324 & 11.99 & 151 & 249 & 295 & 3.041 & 30.61 \\
42 & 1 & 11,140,786 & 0.497 & 0.72 & 145 & 243 & 314 & 5.939 & 334.7 \\
42 & 2 & 11,243,698 & 5.057 & 10.08 & 210 & 390 & 484 & 54.09 & 841.1 \\
60 & 1 & 32,578,390 & 0.385 & 0.60 & 151 & 275 & 361 & 15.27 & 1104 \\
60 & 2 & 32,787,790 & 4.043 & 8.20 & 211 & 432 & 557 & 139.2 & 2596 \\
\bottomrule
\end{tabular*}
\par\smallskip
\begin{tabular*}{\linewidth}{@{\extracolsep{\fill}}rrrrrrrrrrrr@{}}
\toprule
&&\multicolumn{6}{c}{Local search and transfer, per tetrahedron}&
\multicolumn{3}{c}{Local (s)}&Scan (s)\\
\cmidrule(lr){3-8}\cmidrule(lr){9-11}\cmidrule(l){12-12}
$n$ & $k$ & Tests & Moves & Extra & Comp. & Links & Samples & Tree & Setup & Apply & Setup \\
\midrule
8 & 1 & 0.440 & 1.280 & 0.035 & 0.630 & 5.333 & 2.459 & 0.05676 & 0.06447 & 0.00692 & 0.06549 \\
8 & 2 & 0.440 & 18.992 & 0.367 & 8.616 & 15.311 & 8.922 & 0.6896 & 0.6984 & 0.00993 & 0.7136 \\
18 & 1 & 0.371 & 0.507 & 0.016 & 0.213 & 3.502 & 6.541 & 0.2965 & 0.4186 & 0.0849 & 0.4389 \\
18 & 2 & 0.371 & 7.124 & 0.152 & 2.913 & 10.653 & 26.497 & 2.91 & 3.036 & 0.1063 & 3.132 \\
28 & 1 & 0.357 & 0.465 & 0.010 & 0.215 & 3.774 & 7.814 & 1.177 & 1.675 & 0.3272 & 1.646 \\
28 & 2 & 0.357 & 6.601 & 0.099 & 2.977 & 13.294 & 33.825 & 10.99 & 11.47 & 0.4797 & 11.95 \\
\bottomrule
\end{tabular*}
\end{table}

Figure~\ref{fig:scaling} and the upper panel of Table~\ref{tab:scaling}
use a vertex scan at each level. For simply supported BH, the median
of three application times per unknown was $0.082\,\mu\mathrm{s}$ at
$n=8$ and $0.113\,\mu\mathrm{s}$ at $n=60$. Total time per unknown
rises from $26.0$ to
$79.2\,\mu$s. From $n=42$ to 60 the dimension nearly triples and
$m_A$ changes from 210 to 211, yet $m_{\rm phys}$ increases from 484
to 557. At $n=60$ the two BH solves required two and three restarts.
Cumulative process peaks reached $33.2$ GB for BH there and $34.6$ GB
at $n=42$, $k=2$, $\ep=0$.

The lower panel reports median times from three paired trials on one
pinned EPYC 9654 core. We kept the assembled system fixed and reversed
the order of the two methods between successive trials. The scan
constructs a vertex traversal in each chart. The local search
of Lemma~\ref{lem:tree} reuses one predecessor list across charts.
The Setup columns compare the two complete implementations, including
hierarchy construction (Tree) and assembly of the correction. Their
difference cannot isolate the cost of testing eligibility.
Tests count eligibility comparisons, Moves and Extra count initial
and additional tree moves, and Comp.\ counts first completions including
retries. Links and Samples count stored refinement and terminal entries.

At $n=28$ ($1{,}056{,}156$ tetrahedra), local setup took $1.68$ s
for clamping and $11.47$ s for simple support. The corresponding scan
times were $1.65$ and $11.95$ s. All six local runs reproduced the
baseline counts $m_A$ and $m_{\rm phys}$.

\subsection{Experiment II. Local grading}
At $n=8$ each shell halves $h_{\min}$ and adds 246 tetrahedra.
To test Corollary~\ref{thm:aux} we assemble $G$ from jumps and the
Dirichlet form. For $(M,C)=(G,\mathcal B)$ and $(A,B)$ we retain the
extreme Lanczos estimates for $(MCM,M)$ over four Gaussian starts
scaled by $(\diag M)^{-1/2}$ (seeds 123--126).

\begin{table}[!htbp]
\caption{Grading at $n=8$. Above, $\widehat\kappa$ and $m_A$ for $BA$. Below, estimated endpoints $a_\pm$ of $\mathcal B G$ and $b_\pm$ of $BA$ for simple support, with $\widehat\kappa=b_+/b_-$.}\label{tab:depth}
\centering\small\setlength{\tabcolsep}{2pt}
\begin{tabular*}{\linewidth}{@{\extracolsep{\fill}}rrrrrrrrrr@{}}
\toprule
 &&&& \multicolumn{2}{c}{BH} & \multicolumn{2}{c}{$\ep=10^{-2}$} & \multicolumn{2}{c}{$\ep=0$}\\
\cmidrule(lr){5-6}\cmidrule(lr){7-8}\cmidrule(lr){9-10}
$k$ & $L$ & $h_{\max}/h_{\min}$ & Cells/$N$ & $\widehat\kappa$ & $m_A$ & $\widehat\kappa$ & $m_A$ & $\widehat\kappa$ & $m_A$ \\
\midrule
1 & 0 & 1.34 & 1.59 & 141.66 & 76 & 106.97 & 74 & 109.41 & 75 \\
1 & 5 & 43.02 & 2.97 & 160.19 & 81 & 170.06 & 76 & 233.59 & 89 \\
1 & 10 & 1,376.53 & 3.91 & 200.54 & 87 & 203.47 & 80 & 243.93 & 95 \\
1 & 13 & 11,012.25 & 4.43 & 213.77 & 87 & 273.66 & 85 & 245.51 & 100 \\
2 & 0 & 1.34 & 21.91 & 262.28 & 91 & 107.63 & 74 & 108.19 & 74 \\
2 & 5 & 43.02 & 38.75 & 266.41 & 99 & 234.52 & 83 & 319.91 & 101 \\
2 & 10 & 1,376.53 & 50.84 & 270.48 & 104 & 354.80 & 97 & 334.59 & 112 \\
2 & 13 & 11,012.25 & 57.55 & 278.07 & 105 & 477.40 & 108 & 336.84 & 117 \\
\bottomrule
\end{tabular*}
\par\smallskip
\begin{tabular*}{\linewidth}{@{\extracolsep{\fill}}rrrrrrrrrrr@{}}
\toprule
&\multicolumn{5}{c}{$\ep=10^{-2}$}&\multicolumn{5}{c}{$\ep=0$}\\
\cmidrule(lr){2-6}\cmidrule(lr){7-11}
$L$ & $10^4a_-$ & $a_+$ & $10^3b_-$ & $b_+$ & $\widehat\kappa$ & $10^4a_-$ & $a_+$ & $10^3b_-$ & $b_+$ & $\widehat\kappa$ \\
\midrule
0 & 4.5695 & 0.3622 & 9.2910 & 1.0000 & 107.63 & 4.4574 & 0.3148 & 9.2432 & 1.0000 & 108.19 \\
5 & 4.5702 & 1.6813 & 9.2176 & 2.1617 & 234.52 & 4.4580 & 0.7323 & 9.1871 & 2.9391 & 319.91 \\
10 & 4.5702 & 2.3186 & 6.0928 & 2.1617 & 354.80 & 4.4580 & 0.7556 & 9.1872 & 3.0740 & 334.59 \\
13 & 4.5702 & 2.3511 & 4.5282 & 2.1617 & 477.40 & 4.4580 & 0.7588 & 9.1872 & 3.0946 & 336.84 \\
16 & 4.5702 & 2.3632 & 3.9479 & 2.1617 & 547.57 & 4.4580 & 0.7603 & 9.1872 & 3.1050 & 337.98 \\
20 & 4.5702 & 2.3695 & 3.6121 & 2.1617 & 598.47 & 4.4580 & 0.7614 & 9.1872 & 3.1124 & 338.78 \\
\bottomrule
\end{tabular*}
\end{table}

\Needspace{11\baselineskip}
For one SGS sweep $SAe_1=BAe_1=e_1$ by $L^Te_1=0$ in
Lemma~\ref{lem:diag}. Set $E=I-A^{1/2}SA^{1/2}\ge0$ and
$Z=A^{1/2}P\mathcal B^{1/2}$. Then
\[
 I-A^{1/2}BA^{1/2}=E-EZZ^TE\ge0
 \quad\Longleftrightarrow\quad \lambda_{\max}(Z^TEZ)\le1,
\]
by factoring out $E^{1/2}$ on its range. We fix the upper estimate
at one only if Arnoldi on the similar matrix $\mathcal B P^T(A-ASA)P$
gives a value below $1-10^{-6}$ (tolerance $10^{-8}$, seeds 1123--1126).
This gave 40 unit estimates in 128 full-system starts. The residuals
$\norm{CMv-\widehat\lambda v}_M/(|\widehat\lambda|\norm v_M)$
were below $2.6\cdot10^{-11}$ for both problems. They measure
eigenpair accuracy without certifying extremality.

Table~\ref{tab:depth} gives $m_A$ through $L=13$ and only spectra at
$L=16,20$. Percentages and mean increments use unrounded estimates.
For simple support at $\ep=10^{-2}$ over $L=10$--20, $a_-$ stays near
$4.57\cdot10^{-4}$ and $a_+/a_-$ rises by $2.19\%$. With $b_+$ near
$2.162$, a $40.71\%$ drop in $b_-$ raises $\widehat\kappa$ from $354.80$
to $598.47$. The mean increases per shell over $L=10$--13, 13--16 and
16--20 are $40.86$, $23.39$ and $12.72$, respectively. In the last
interval $\widehat\kappa$ still rises by $9.29\%$. The uniform bound in
Theorem~\ref{thm:main} allows this variation. The data do not establish
a plateau. At $\ep=0$ the rise over $L=10$--20 is $1.25\%$.

From $L=10$ to 13 at $\ep=10^{-2}$, $\widehat\lambda_{\min}(BA)$ falls
by $25.65\%$ for clamping (no face splines) and $25.68\%$ for simple
support. Let $\mu_\pm$ be the exact spectral endpoints of $\mathcal B G$.
For $\norm v_A=1$, $r=Av$ and $q=P^T(I-AS)r$, \eqref{eq:B} and the spectral theorem give
\[
 v^TABA v=r^TSr+q^T\mathcal B q,\qquad
 \mu_-q^TG^{-1}q\le q^T\mathcal B q\le\mu_+q^TG^{-1}q .
\]
For a minimizing $v$, $\mu_\pm$ alone determine neither $r^TSr$ nor the
size or direction of $q$.

The shared eligibility search used $0.412$--$0.464$ comparisons per
tetrahedron. Over $L=10$--13, 13--16 and 16--20, simple support added
on average $74{,}680$, $74{,}901$ and $74{,}890$ tree cells per shell,
against $5{,}784$ for clamping. This gives $71.97$ versus $5.54$ cells
per tetrahedron at $L=20$.

\subsection{Experiment III. The transition between bending and diffusion}
Fix $n=8$, $L=10$ and the spline selection. At $\ep=10^{-4}<h_{\min}$
the full estimates in Table~\ref{tab:transition} are within $1.2\%$
of their Poisson values, while the auxiliary estimates exceed theirs by
$43\%$ and $36\%$. These data describe solver performance on a fixed
mesh. Equation~\eqref{eq:limit} concerns the joint solution limit.

\begin{table}[!htbp]
\caption{Fixed mesh ($n=8$, $L=10$, $\alpha=1$). The estimates $\widehat\kappa_a$ and $\widehat\kappa$ refer to $\mathcal B G$ and $BA$.}\label{tab:transition}
\centering\small\setlength{\tabcolsep}{2pt}
\begin{tabular*}{\linewidth}{@{\extracolsep{\fill}}rrrrrrrrrrr@{}}
\toprule
&&&\multicolumn{4}{c}{Clamped}&\multicolumn{4}{c}{Simply supported}\\
\cmidrule(lr){4-7}\cmidrule(l){8-11}
$\ep$ & $h_{\min}/\ep$ & $h_{\max}/\ep$ & $\widehat\kappa_a$ & $\widehat\kappa$ & $m_A$ & $m_{\rm phys}$ & $\widehat\kappa_a$ & $\widehat\kappa$ & $m_A$ & $m_{\rm phys}$ \\
\midrule
$10^{-1}$ & 0.00157 & 2.17 & 2069.3 & 176.84 & 78 & 111 & 2109.3 & 233.78 & 94 & 138 \\
$10^{-2}$ & 0.0157 & 21.7 & 5197.4 & 203.47 & 80 & 108 & 5073.3 & 354.80 & 97 & 128 \\
$10^{-4}$ & 1.57 & 2,165 & 2222.1 & 241.29 & 93 & 125 & 2309.7 & 331.01 & 110 & 143 \\
$0$ & --- & --- & 1559.1 & 243.93 & 95 & 128 & 1694.9 & 334.59 & 112 & 147 \\
\bottomrule
\end{tabular*}
\end{table}

\FloatBarrier
\Needspace{18\baselineskip}
\subsection{Experiment IV. The effect of the auxiliary corrections}
For $k=2$, $L=10$ replace $\mathcal B$ in \eqref{eq:B} by
$(P^TAP)^{-1}$ (Galerkin), $0.00025D_0^{-1}$ (original nodal term)
or zero (SGS). Allow 1200 steps for Full and 1000 for the controls,
limiting each nodal-only or SGS solve to 35 s for $n\ge18$.

\begin{table}[!htbp]
\caption{$k=2$, $L=10$. Matched times in seconds. A dash means the residual test was unmet.}\label{tab:corrections}
\centering\small\setlength{\tabcolsep}{2pt}
\begin{tabular*}{\linewidth}{@{\extracolsep{\fill}}rlrrrrrr@{}}
\toprule
&&\multicolumn{3}{c}{BH}&\multicolumn{3}{c}{$\ep=10^{-2}$}\\
\cmidrule(lr){3-5}\cmidrule(l){6-8}
$n$ & Method & $m_A$ & $m_2$ & $T_{\rm match}$ & $m_A$ & $m_2$ & $T_{\rm match}$ \\
\midrule
8 & Full & 104 & 169 & 2.2 & 97 & 128 & 4.71 \\
8 & Galerkin & 48 & 69 & 1.01 & 52 & 62 & 3.16 \\
8 & Nodal only & 260 & 398 & 2.19 & 166 & 240 & 5.92 \\
8 & SGS only & 282 & 423 & 1.11 & 170 & 253 & 3.23 \\
18 & Full & 151 & 295 & 30.6 & 95 & 143 & 39.5 \\
18 & Galerkin & 45 & 72 & 92.5 & 54 & 66 & 68.5 \\
18 & Nodal only & $>676$ & $>714$ & --- & $>265$ & $>277$ & --- \\
18 & SGS only & 945 & $>1000$ & --- & 323 & $>385$ & --- \\
\bottomrule
\end{tabular*}
\end{table}

Galerkin is faster at $n=8$. At $n=18$ it takes fewer iterations
but its BH setup costs $63.47$ s against $3.04$ s for Full.
The matched times are then $3.0$ and $1.7$ times those of Full
(Table~\ref{tab:corrections}). At $n=18$ the nodal-only BH runs reached
the time limit with $\zeta_2=0.0260$ after 714 steps and relative
energy error $9.07\cdot10^{-8}$ after 676 steps on the separate load.

\FloatBarrier
\section{Concluding remarks}\label{sec:conclusions}
Both stable decompositions control the bending and Dirichlet
energies simultaneously. For either boundary condition, one Morley
transfer and one spline hierarchy suffice for all $\ep$. In the auxiliary
inverse~\eqref{eq:aux} only the diagonal matrices $D_0$ and $W$ vary with $\ep$.
Theorem~\ref{thm:main} bounds the condition number uniformly in mesh size,
grading and $\ep$, including the Poisson limit. With linear-cost relaxation,
setup, storage and application are $O(N)$ without a refinement history.

\begingroup
\small
\interlinepenalty=10000

\endgroup
\end{document}